\documentclass[12pt,letterpaper]{amsart}
\usepackage{amsmath}
\usepackage{amsthm}
\usepackage{bbm}
\usepackage{amsfonts,amssymb,bm}
\usepackage{fancyhdr}
\usepackage{mathrsfs}
\usepackage{appendix}
\usepackage{mathtools}
\usepackage{graphicx}
\usepackage[all]{xy}
\usepackage{color}
\usepackage{enumerate}
\usepackage{comment}
\usepackage{stmaryrd} % \mapsfrom
\usepackage{amssymb}

\usepackage[pagebackref]{hyperref}
\usepackage{tikz-cd}
\usepackage[alphabetic]{amsrefs}

\usepackage{geometry} 

\usepackage{todonotes}
\usepackage{float} 
\usepackage{amsthm}

\newtheorem{thm}{Theorem}[section]
\newtheorem{defi}[thm]{Definition}
\newtheorem{lem}[thm]{Lemma}
\newtheorem{cor}[thm]{Corollary}
\newtheorem{prop}[thm]{Proposition}
\newtheorem{claim}[thm]{Claim}

\newtheorem{rmk}[thm]{Remark}

\theoremstyle{definition}

\theoremstyle{remark}
\newtheorem{remark}[thm]{Remark}

\usepackage{hyperref}

\def\min{{\rm min}}
\def\max{{\rm max}}
\def\inf{{\rm inf}}
\def\sup{{\rm sup}}
\def\lim{{\rm lim}}
\def\limsup{{\rm lim\,sup}}

\def\dif{{\rm d}}

\def\Supp{{\rm Supp}}
\def\gr{{\rm gr}}

\def\wt{{\rm wt}}

\def\Proj{{\rm Proj}}
\def\Spec{{\rm Spec}}

\def\log{{\rm log}}
\def\vol{{\rm vol}}

\def\Val{{\rm Val}}

\def\lct{{\rm lct}}
\def\DH{{\rm DH}}

\def\div{{\rm div}}

\def\Cl{{\rm Cl}}

\def\reeb{{\mathbf{t}^+_\mathbb{\IR}}}

\def\Reeb{\mathfrak{t}_\mathbb{R}^+}

\def\BH{\mathbf{H}}

\def\BW{\mathbf{W}}

\def\B0{\mathbf{0}}

\def\hVol{\widehat{\rm Vol}}

\def\tR{\tilde{R}}

\newcommand{\hvol}{{\widehat{\rm vol}}}

\newcommand{\IA}{{\mathbb A}}

\newcommand{\IG}{{\mathbb G}}

\newcommand{\Ik}{{\mathbbm k}}

\newcommand{\IN}{{\mathbb N}}

\newcommand{\IQ}{{\mathbb Q}} 
\newcommand{\IR}{{\mathbb R}}

\newcommand{\IT}{{\mathbb T}}

\newcommand{\IZ}{{\mathbb Z}}

\newcommand{\CB}{{\mathcal B}}
\newcommand{\CC}{{\mathcal C}}

\newcommand{\CF}{{\mathcal F}}

\newcommand{\CO}{{\mathcal O}}

\newcommand{\CS}{{\mathcal S}}

\newcommand{\CW}{{\mathcal W}}
\newcommand{\CX}{{\mathcal X}}

\newcommand{\cB}{\mathcal{B}}
\newcommand{\cC}{\mathcal{C}}
\newcommand{\cD}{\mathcal{D}}
\newcommand{\cE}{\mathcal{E}}
\newcommand{\cF}{\mathcal{F}}

\newcommand{\cL}{\mathcal{L}}

\newcommand{\cO}{\mathcal{O}}

\newcommand{\cS}{\mathcal{S}}

\newcommand{\cW}{\mathcal{W}}
\newcommand{\cX}{\mathcal{X}}
\newcommand{\cY}{\mathcal{Y}}
\newcommand{\cZ}{\mathcal{Z}}

\newcommand{\bA}{\mathbb{A}}

\newcommand{\bN}{\mathbb{N}}

\newcommand{\bQ}{\mathbb{Q}}

\newcommand{\bR}{\mathbb{R}}

\newcommand{\bT}{\mathbb{T}}
\newcommand{\bZ}{\mathbb{Z}}

\newcommand{\fa}{\mathfrak{a}}

\newcommand{\fm}{\mathfrak{m}}

\newcommand{\seq}{\subseteq}
\newcommand{\la}{\langle}
\newcommand{\ra}{\rangle}

\newcommand{\bu}{\bullet}
\newcommand{\lam}{\lambda}
\newcommand{\D}{\Delta}

\newcommand{\Ga}{\Gamma}
\newcommand{\vep}{\varepsilon}
\newcommand{\Coeff}{\mathrm{Coeff}}

\begin{document}
\title{Boundedness of Fano Fibration Germs}

\author{Zhixiu Fan}
\address{School of Mathematical Sciences, Fudan University, Shanghai 200433, China}
\email{23110180008@m.fudan.edu.cn}

\author{Linsheng Wang}
\address{Kaiyuan International Mathematical Sciences Institute, Changsha, 410000, China}
\address{Shanghai Center for Mathematical Sciences, Fudan University, Shanghai, 200438, China}
\email{linsheng\_wang@fudan.edu.cn}

\begin{abstract}
Fix an integer $n>0$, a real number $\vep>0$ and a finite subset $I\seq[0,1]\cap\bQ$. We prove that the set of $n$-dimensional K-semistable polarized log Fano fibration germs $(X, \D; \xi)\to Z\ni o$ satisfying $\Coeff(\D)\seq I$ and $\BW(X,\D)\ge \vep$ is bounded. We also prove that for any $\eta>0$, the set of $n$-dimensional log Fano fibration germs $(X,\D)\to Z\ni o$ such that every nonzero coefficient of $\D$ is at least $\eta$ and $\BW(X,\D)\ge \vep$ is log bounded up to special degeneration.
\end{abstract}
\maketitle

\tableofcontents

Throughout, we work over an algebraically closed field $\Ik$ of characteristic $0$. 

\section{Introduction} 
\label{Section: Introduction}

%K-stability is an algebraic condition detecting the existence of certain canonical metric on an Kahler manifold. It was introduced by Tian and reformulated algebraically by Donaldson. 

%有界性是双有理几何研究的核心问题之一，这是各种模空间理论遇到的首个问题。 Fano簇的有界性问题与代数K稳定性密切相关。 在整体方面，基于Birkar对于BAB猜想的证明，江辰证明了固定维数以及alpha不变量下有界的一族Fano簇是有界的，在局部方面，

%By the celebrated work of \cite{LXZ19}

%It is the first obstruction when bulilding a moduli theory. 
Boundedness is one of the central problems in birational geometry. 
In recent years, remarkable progress has been made on boundedness problems through the use of K-stability. 
In the global setting, building on Birkar's proof of the BAB conjecture \cite{Bir19,Bir21}, Jiang \cite{Jia17} proved that K-semistable Fano varieties of fixed dimension with anti-canonical volumes bounded away from zero form a bounded family. In the local setting, building on \cite{Zhuang23a,Zhuang23b}, Xu and Zhuang \cite{XZ24} proved that K-semistable Fano cone singularities of fixed dimension with local volumes bounded away from zero form a bounded family. In this paper, we study the boundedness problem of Fano fibration germs (see Section \ref{subsection: Notation and conventions} for the precise definition), which can be seen as a relative theory interpolating between the global and local settings. 

\begin{thm}\label{Theorem. Boundedness of K-ss FFG}
  Fix $n\in \bZ_{>0}, \epsilon>0$ and a finite set $I\seq [0,1]\cap \bQ$. Let $\cS$ be the set of $n$-dimensional K-semistable polarized log Fano fibration germs $f:(X,\D;\xi)\to Z\ni o$ satisfying $\Coeff(\D)\seq I$ and $\BW(X,\D)\ge \epsilon.$
  Then $\cS$ is bounded.
\end{thm}

The notions of weighted volume $\BW(X)$ of a Fano fibration germ $X\to Z\ni o$ and K-stability of a polarized Fano fibration germ $(X;\xi)\to Z\ni o$ were introduced by Sun and Zhang \cite{SZ24}. See also \cite{HMQWZ} for the log version and other equivalent formulations of K-stability. Theorem \ref{Theorem. Boundedness of K-ss FFG} answers a question in \cite[Section 6.3]{SZ24}. 

Indeed, we will prove a more general result, Theorem \ref{Theorem. Boundedness of FFG with ratio bdd from below}, where the K-semistability assumption is 
replaced by a positive lower bound on the {\it weighted volume ratio} 
$$\Theta(X,\D;\xi):=\frac{\BW(X,\D)}{\BW_{X,\D}(\wt_\xi)}.$$
This is a relative analogue of the volume ratio of a polarized log Fano cone singularity introduced in \cite[Definition 2.13]{Zhuang23b}.
Note that $(X,\D;\xi)\to Z\ni o$ is K-semistable if and only if $\Theta(X,\D;\xi)=1$.

As a consequence of Theorem \ref{Theorem. Boundedness of K-ss FFG} and the stable degeneration theorem for log Fano fibration germs \cite[Theorem 1.1]{HMQWZ}, we have the following discreteness result for weighted volumes. 

\begin{cor}\label{Corollary. Weighted volume discrete away from 0}
Fix $n\in \bZ_{>0}$ and a finite set $I\seq [0,1]\cap \bQ$. Then the set $$\BW_{n,I}=\bigg\{
\BW(X,\Delta) \;\bigg|\;
\begin{aligned}
&f: (X,\Delta) \to Z \ni o
\text{ is a log Fano fibration germ},\\[-1pt]
&\dim X=n,\,\,\Coeff(\Delta)\subseteq I
\end{aligned}
\bigg\}$$
is discrete away from zero. 
\end{cor}

For arbitrary log Fano fibration germs, we still have the following special boundedness result without assuming K-semistability. In this case, we only require the nonzero coefficients of the boundary to be bounded away from zero.
%and only assume the coefficients of the boundaries are bounded away from zero. 

\begin{thm}\label{Theorem. special boundedness: general case}
    Fix $n\in \bZ_{>0}$ and $\eta, \epsilon>0$. Let $\cS$ be the set of $n$-dimensional log Fano fibration germs $(X,\D)\to Z\ni o$ such that every nonzero coefficient of $\D$ is at least $\eta$ and $\BW(X,\D)\ge \epsilon$.
     Then $\cS$ is %specially bounded. 
     log bounded up to special degeneration.
\end{thm} 

In the local setting, Theorem \ref{Theorem. special boundedness: general case} was conjectured in \cite[Conjecture 8.9]{HLQ23} and proved in \cite[Theorem 4.8]{Zhuang23a} combining with \cite[Theorem 1.3]{XZ24}. Roughly speaking, a set of log Fano fibration germs $\CS$ is {\it log bounded up to special degeneration} if there exists a log bounded set $\CS'$ of fibration germs such that every element of $\CS$ admits a special degeneration to some element of $\CS'$. For the precise definition, see Definition \ref{Definition. Special boundedness}.

A key ingredient in the proofs of Theorems \ref{Theorem. Boundedness of K-ss FFG} and \ref{Theorem. special boundedness: general case} is the following comparison between local volumes, weighted volumes and log canonical volumes. It refines \cite[Theorem 4.10]{HQZ25} and answers a question raised by \cite{Qi26}. Recall that the {\it log canonical volume} $\hVol_{X,\D}(H)$ of a $\IQ$-divisor $H$ was introduced in \cite[Definition 3.9]{HQZ25}. 

\begin{thm}\label{Theorem. hvol ge 1/r W and W ge lc volume}
    Let $(X,\D)\to Z\ni o$ be a log Fano fibration germ. Choose $l_0\in \bZ_{>0}$ such that $l_0\D$ is integral, and let $p\in(C,\D_C)$ be the relative cone associated to the Weil divisor $L:=-l_0(K_X+\D)$. Then we have
    \begin{eqnarray*}
    l_0 \cdot \hvol(p,C,\D_C)
    \ge \BW(X,\D) 
    \ge \hVol_{X,\D}(H)
    \end{eqnarray*}
for any $\bQ$-divisor $H\sim_{\bQ,Z}-(K_X+\D)$. 
\end{thm}

%{\color{blue} Linsheng: have changed the Weil index `$r$' by `$l_0$' throught the paper. }
In connection with the termination of filps, Sun and Zhang \cite[Section 6.3]{SZ24} suggested studying the lower bounds for weighted volumes along MMPs.
As an application of Corollary \ref{Corollary. Weighted volume discrete away from 0} and Theorem \ref{Theorem. hvol ge 1/r W and W ge lc volume}, we obtain the following finiteness results for general type MMPs. 

\begin{cor}\label{Corollary. bound weihgted volume in MMP}
    Let $(X,\D)$ be a projective $\bQ$-factorial klt pair such that either $K_X+\D$ or $\D$ is big. Then there exists a finite set $S\seq \bR_{>0}$, depending only on $(X,\D)$, with the following property. For every extremal contraction $(X',\D')\to Z$ occurring in any $(K_X+\D)$-MMP starting from $(X,\D)$, and every closed point $o\in Z$, the weighted volume $\BW(X',\D')$ of the log Fano fibration germ $f':(X',\D')\to Z\ni o$ belongs to $S$.
\end{cor}

Indeed, we can prove a more general result in the spirit of \cite[Theorem 3.2]{HQZ25} (see Remark \ref{rmk. BW along MMP type contractions}).
We remark that Corollary \ref{Corollary. bound weihgted volume in MMP} also follows immediately from the termination result \cite{Has26} proved recently. 
%together with the constructibility of weighted volumes \cite[Corollary 5.18]{HMQWZ}
Our proof does not rely on termination. It is natural to ask whether Corollary \ref{Corollary. bound weihgted volume in MMP} holds without the bigness assumption and whether the finiteness of weighted volumes along MMPs can be used to study termination.

\medskip
\noindent
{\bf Outline of the proofs}. The key ingredients in the proof of Theorem \ref{Theorem. Boundedness of K-ss FFG}
are the relative cone construction and the comparison of volumes in Theorem \ref{Theorem. hvol ge 1/r W and W ge lc volume}. Given a K-semistable polarized log Fano fibration germ $(X,\D;\xi)\to Z\ni o$, let $p\in (C,\D_C)$ be the relative cone as in Theorem \ref{Theorem. hvol ge 1/r W and W ge lc volume}. In particular, the local volume $\hvol(p,C,\D_C)$ is bounded away from zero. To apply \cite[Theorem 1.4]{XZ24}, we need to find a suitable lift of $\xi$ to the Reeb cone of $(C,\D_C)$ such that the volume ratio is also bounded away from zero.

A key observation is that by taking a suitable linear combination of $\xi$ and the co-weight vector $\rho$ corresponding to the natural $\IG_m$-action on $(C,\D_C)$, we can bound the normalized volume of the resulting Reeb vector from above in terms of $\BW_{X,\D}(\wt_\xi)$ (Lemma \ref{Lemma. hvol(w)  le  l_0^-1(1+e) A^n W(v)}). Together with K-semistablity, this gives us the desired lower bound of the volume ratio. Thus the polarized relative cones form a bounded family by \cite[Theorem 1.4]{XZ24}. We then recover the boundedness of the original polarized fibration germs by taking suitable quotients as in \cite{HQZ25}.

For Theorem \ref{Theorem. special boundedness: general case}, the local K-stability theory \cite{XZ22,XZ24} and Theorem \ref{Theorem. hvol ge 1/r W and W ge lc volume} imply the case when the coefficients of $\D$ belong to a fixed finite set (see Theorem \ref{Theorem. special bdd finite coeff case}). In general, inspired by \cite[Theorem 4.8]{Zhuang23a}, we would like to round up the coefficients of $\D$ to a fixed finite set of rational numbers and reduce to the previous case.

However, there are two difficulties. First, unlike the local setting, increasing the coefficients may destroy the relative ampleness of $-(K_X+\D)$. To address this issue, we show that $-(K_X+(1+\delta)\D)$ remains big over $Z$ for some uniform $\delta>0$ (Proposition \ref{Proposition. bound pe-threshold}), and pass to the ample model after rounding up. 
The second difficulty is to ensure that the resulting pair on the ample model is still klt. This can be settled by establishing a birational version of the local-to-global volume estimate of \cite[Theorem 4.30]{HMQWZ} (see Proposition \ref{Proposition. birational-version local-to-global inequality}). Combined with \cite[Theorem 3.1]{Zhuang23a}, this allows us to choose an enlarged bounary $\D^+$ so that the resulting pair on the ample model is klt and its weighted volume is still bounded away from zero. 
We can then apply Theorem \ref{Theorem. special bdd finite coeff case} and lift the resulting special degeneration to the original fibration germ. 
Finally, we may apply \cite[Theorem 4.13]{HQZ25} to derive the special boundedness.

\medskip
\noindent {\bf Acknowledgments}. 
The authors would like to thank Jingjun Han, Chen Jiang, Lu Qi for helpful discussions. 
LW is partially supported by NKRD Program of China (\#2025YFA1018100). ZF would like to thank his advisor Chen Jiang for constant support and encouragement, and he is supported by NKRD Program
of China (\#2023YFA1010600) and NSFC for Innovative
Research Groups (No. 12121001).

\medskip
\noindent {\bf Declaration on the Use of AI}. The authors began working on this project in January 2026 and obtained the main results in September 2026. During the preparation of this manuscript, GPT-5.6 Sol and GPT-6 Astra were used to assist with the computations in Lemmas \ref{Lemma. vol of the induced cone valuation} and \ref{Lemma. hvol(w)  le  l_0^-1(1+e) A^n W(v)} and suggest Proposition \ref{Proposition. birational-version local-to-global inequality}. LLM was also used to check the proofs and improve the exposition and language of the manuscript.
%GPT-5.6 and Kimi-3.1 were used for language editing and for identifying possible typographical, expository, and logical issues. 
All arguments and computations
were independently verified by the authors, who take full responsibility for the
content of the manuscript.

%The authors reviewed all AI-assisted output and take full responsibility for the content of the manuscript.
%All mathematical ideas, arguments, and results presented in this manuscript were developed by the authors. After completion of the initial draft, AI tools were used only to improve the language and presentation and to assist in identifying possible typographical, expository, and logical issues. The authors take full responsibility for the content of the manuscript.

\section{Preliminaries}
\label{Section: Preliminary}

In this section, we collect some preliminary results that will be used throughout the article. We follow the standard terminology of \cites{KM98,Kol13}.

\subsection{Notation and conventions}
\label{subsection: Notation and conventions}

A \emph{variety} $X$ is a separated integral scheme of finite type over $\Ik$. We use $\Ik(X)$ to denote the function field of $X$. All varieties are quasi-projective unless otherwise stated. A \emph{pair} consists of a normal variety $X$ and an effective $\bQ$-divisor $\Delta$ on $X$. It is a \emph{log pair} if $K_X+\Delta$ is $\bQ$-Cartier. A {\it singularity} $x\in (X,\D)$ consists of a pair $(X,\D)$ and a closed point $x\in X$. We denote by $\Coeff(\D)$ the (finite) set of coefficients of $\D$, including $0$ by convention. We write $\Coeff(\D)\ge \epsilon$ if every nonzero coefficient of $\D$ is at least $\epsilon$. 
%The notation of \emph{klt}, \emph{plt}, and \emph{log canonical} pairs is defined as in \cite[Definitions 2.34 and 2.37]{KM98}.%We denote by $\IN$ the semigroup of non-negative integers. 
A pair $(X,\Delta)$ is called \emph{log smooth} if $X$ is smooth and $\Supp(\Delta)$ is a simple normal crossing (SNC) divisor.
 %A \emph{stratum} of a log smooth pair $(X,\Delta=\sum_{i\in I} b_i B_i)$, where $B_i$ are the irreducible components of $\Delta$, is defined to be a connected component of $B_J:=\cap_{j\in J} B_j$ for some $J\subseteq I$, where, by convention, $B_\varnothing = X$.
%A {\it log smooth model} $\pi: (Y,E)\to X$ of a pair $(X,\D)$ consists of a proper birational morphism $\pi : Y\to X$ and a reduced divisor $E$ on $Y$, such that $(Y, \Supp(E+\Ex(\pi)+\pi^{-1}_*\D))$ is log smooth. 
% and is {\it toroidal} if it is locally a quotient of SNC pairs by abelian groups. % and $B^\circ_\emptyset = X\setminus \Supp(\Delta)$.

%Let $f\colon X\to Z$ be a morphism and $z\in Z$ a point. We denote by $X_z:=f^{-1}(z)$ the scheme-theoretic fiber over $z$.

A {\it test configuration} of a pair $(X,\D)$ consists of the following data:
\begin{enumerate}
    \item A pair $(\cX,\cD)$ and a flat morphism $\pi:\cX\to \IA^1$.
    \item A $\IG_m$-action on $(\cX,\cD)$ lifting the canonical multiplication action of $\IG_m$ on $\IA^1$.
    \item An isomorphism $(\cX_t,\cD_t)\cong (X,\D)$ for all $0\neq t\in \IA^1$.
\end{enumerate}

A {\it test configuration} of a singularity $x\in (X,\D)$ consists of a test configuration $(\cX,\cD)\to \IA^1$ of the pair $(X,\D)$ and a $\IG_m$-equivariant section $\sigma:\IA^1\to \cX$ such that $\sigma(t)=x$ for $t\neq 0$  the isomorphism $(\cX_t,\cD_t)\cong (X,\D)$. When $(X,\D)$ is klt, the test configuration $(\cX,\cD)\to \IA^1$ is called {\it special} if $(\cX,\cX_0+\cD)$ is plt. In this case $(\cX_0,\cD_0)$ is also klt (by adjunction). %and we call $\sigma(0)\in (\cX_0,\cD_0)$ a {\it special degeneration} of $\in (X,\D)$.  

Let $f:X\dasharrow Y$ be a birational map and let $D$ be a $\bQ$-Cartier $\bQ$-divisor on $Y$. The {\it birational pullback} $f^*D$ is defined as $p_*q^*D$ where $p:Z\to X$ and $q:Z\to Y$ is a resolution of the indeterminancy of $f$.

Let $(X,\D)$ be a log pair. We say that $v$ is a {\it valuation} on $X$ if it is an $\bR$-valuation on $\Ik(X)$ centered on $X$, and denote by $\Val_X$ the set of valuations on $X$. Let $c_X(v)\in X$ denote its centre. The {\it log discrepancy function} 
$$A_{X,\D}:\Val_X\to \bR\cup \{+\infty\},$$
is defined in \cite{JM12} and \cite[Theorem 3.1]{BdFFU15}. %It is possible that $A_{X,\D}(v)=+\infty$ for some $v\in \Val_X$ (\cite[Remark 5.12]{JM12}). 
We denote by $\Val^*_X$ the set of valuations $v\in\Val_X$ with $A_{X,\D}(v)<+\infty$.

Let $\pi:Y\to X$ be a proper birational morphism, and let $E=\sum_{i=1}^r E_i$ be a reduced divisor on $Y$ such that $(Y,E)$ is log smooth. $\eta$ is the generic point of an irreducible component of $\cap_{i=1}^r E_i$. For $\alpha=(\alpha_1,...,\alpha_r)\in \bR^r_{\ge 0}$. We define the valuation $v_\alpha$ by
$$v_\alpha(s)=\min\{\sum_{1\le i\le r}\alpha_i\beta_i\,|\, s_\beta\neq 0\}$$
for any $s=\sum_\beta s_\beta z^\beta\in \hat{\cO}_{Y,\eta}$, where $z_1,...,z_r\in\hat{\cO}_{Y,\eta}$ are local functions such that $E_i=(z_i=0)$. The valuation $v_\alpha$ is called a {\it quasi-monomial valuation} on $X$.

%\subsection{Fibrations}

A {\it fibration} is a projective surjective morphism $f: X\to Z$ between normal varieties such that $f_*\CO_X = \CO_Z$. % In this case, $f$ has connected fibers. If $X$ is normal, then $Z$ is normal. 
A \emph{fibration germ} $f:X\to Z\ni o$ consists of a fibration $f:X\to Z$ where $Z$ is affine, and a closed point $o\in Z$. 
We say that $f$ is \emph{of fiber type} if $\dim X>\dim Z$. 
%If $f:X\to Z\ni o$ is a fibration germ and $(X,\Delta)$ is a log pair, slightly abusing the notation, we also say that $f:(X,\Delta)\to Z\ni o$ is a fibration germ. 
%A fibration $(X,\D)\to Z$ is \emph{klt} if the total space $(X,\Delta)$ has klt singularities. 
A fibration germ $f:(X,\D)\to Z\ni o$ is {\it log Fano} (resp. {\it weak log Fano}) if $(X,\D)$ is klt and $-(K_X+\D)$ is $f$-ample (resp. $f$-nef and $f$-big). 
%A $\IQ$-divisor $0\le \Gamma\sim_{\IQ,Z} -(K_X+\D)$ is called a {\it $\IQ$-complement} of a log Fano fibration germ $f:(X,\D)\to Z\ni o$ if $(X,\D+\Gamma)$ is log canonical, and there exists a log canonical center $W$ such that $W\subset f^{-1}(o)$. 

%\begin{rmk}\rm Since $L$ is ample over $Z$, for any $m\gg 0$, there exists a sequence $s_0,\cdots, s_N \in R_m$ of $R_0$-generators such that the map $\varphi: X = \Proj_{R_0} R^{(m)} \to \IP^N_Z = \Proj_{R_0} R_0[X_0,\cdots, X_N]$ induced by $X_i\mapsto s_i$ is a closed embedding. Hence, $R_m$ is base point free. However, in the setting of Fano fibrations, $H^0(X,mL)$ may have fixed divisors. The space $R_m$ can be viewed as the movable part of $H^0(X,mL)$. \end{rmk}

%Let $(X,\D^+)$ be a log canonical pair. A valuation $v\in\Val^*_X$ is called a {\it log canonical place} of $(X,\D^+)$ if $A_{X,\D^+}(v)=0$. Denote by $$\LC(X,\D^+):=\{v\in \Val^*_X\,\,|\,\, A_{X,\D^+}(v)=0\}.$$

Let $f:(X,\D)\to Z\ni o$ be a fibration germ. Set 
$$\Val_{X,o}:=\{v\in\Val_X\,|\, c_X(v)\in f^{-1}(o)\}, \quad \text{and}\,\,\, \Val^*_{X,o}:=\Val^*_X\cap \Val_{X,o}.$$ 
Let $L$ be an $f$-ample $\bQ$-Cartier $\bQ$-divisor on $X$. Fix $l_0\in \bZ_{>0}$ such that $l_0L$ is Cartier. Set $$R=\oplus_{m\in l_0 \IN} R_m,\quad R_m = H^0(X,mL),$$ and let $\fm\subset R_0$ be the maximal ideal of $o\in Z$. 
We have an isomorphism $X\cong \Proj_{R_0}R$. 
For $v\in \Val_{X}$ and $0\neq s\in R_m$, write $v(s):=v(\div(s))$, where $\div(s)$ is the zero divisor of $s$. The induced filtration on $R$ is given by  
$$\cF^\lambda_v R_m:=\{s\in R_m\,|\, v(s)\ge \lambda\}.$$
When $v\in \Val^*_{X,o}$ and $L=-(K_X+\D)$ is $f$-ample, $\cF_v$ is a {\it linearly bounded $\fm$-filtration} in the sense of \cite[Definition 2.6]{HMQWZ}. Throughout this paper, a filtration on $R$ means a linearly bounded $\fm$-filtration.

\subsection{Local volume}
Let $x\in (X,\D)$ be an $n$-dimensional klt singularity. For $v\in \Val_{X,x}$, set $\fa_m(v):=\{f\in \cO_{X,x}\,|\, v(f)\ge m\}$. The {\it volume} of $v$ is defined as $$\vol(v)=\vol_{X,x}(v)=\mathop{\limsup}_{m\to \infty}\frac{\ell(\cO_{X,x}/\fa_m(v))}{m^n/n!}.$$
For $v\in \Val^*_{X,x}$, we define the {\it normalized volume} of $v$ as 
$$
\hvol_{X,\D}(v) := A_{X,\D}(v)^n\cdot \vol_{X,x}(v).
$$
The {\it local volume} of $x\in (X,\D)$ is defined as 
$$\hvol(x,X,\D):=\mathop{\inf}_{v\in \Val^*_{X,x}}\hvol_{X,\D}(v).$$
It is positive by \cite[Theorem 1.2]{Li18}.

\subsection{Weighted volume} 
We recall the weighted volume of a log Fano fibration germ discussed in \cite[Section 4]{HMQWZ}, which is first introduced by \cite{SZ24}.
Let $f:(X,\D)\to Z\ni o$ be a log Fano fibration germ with $\dim X=n$. Let $L=-(K_X+\D)$, fix $l_0\in \bZ_{>0}$ such that $l_0L$ is Cartier and $f$-very ample, and let $R=\oplus_{m\in l_0\bN}R_m$, where $R_m=H^0(X,mL)$.

\begin{defi}
    For any filtration $\cF$ on $R$ and $t\in \bR$, we define:
    $$\vol(\cF;t):=\mathop{\limsup}_{m\to\infty}\frac{\ell(R_m/\cF^{mt}R_m)}{m^n/n!},\quad \DH_\cF:=\frac{\dif}{\dif t}\vol(\cF;t).$$ 
\end{defi}
The limit exists by \cite[Theorem 4.4]{HMQWZ}, and the differentiation is taken in the sense of distributions \cite[Definition 3.1.1]{Hor03}. 

\begin{comment}
\begin{defi}
The $\BH$-{\it functional} of a filtration $\cF$ is defined by $$\BH_{X,\D}(\cF):=\mu_{X,\D}(\cF)-\tilde{S}(\cF),$$ 
where $\tilde{S}(\cF)=-\log\biggl(\int_{-\infty}^{+\infty}e^{-x}\cdot\DH_\cF(\dif x)\biggr)$.
The $\BH$-invariant of the log Fano fibration germ $(X,\D)\to Z\ni o$ is defined by $$\BH(X,\D):=\inf_\cF \BH_{X,\D}(\cF),$$ where the infimum runs over all filtration $\cF$ on $R$. For the definition of {\it log canonical slope} $\mu_{X,\D}(\cF)$ of $\cF$, we refer to \cite[Definition 2.8]{HMQWZ}.   
\end{defi}
\end{comment}
\begin{defi}\rm Set $\DH_v:=\DH_{\cF_v}$. The {\it weighted volume} of a valuation $v\in \Val^*_{X,o}$ is defined by $$\BW_{X,\Delta}(v):=\int_0^\infty e^{A_{X,\D}(v)-x}\DH_v(\dif x).$$
%If $v\in \Val_{X,o}$ with $A_{X,\D}(v)=+\infty$, then we set $\BW_{X,\D}(v)=+\infty$ by convention. 
The {\it weighted volume} of the log Fano fibration germ $(X,\D)\to Z\ni o$ is defined by $$\BW(X,\D):=\mathop{\inf}_{v\in\Val^*_{X,o}}\BW_{X,\D}(v).$$
\end{defi}

\begin{remark} Let $\BH(X,\D)$ denote the $\BH$-invariant of \cite[Definition 4.25]{HMQWZ}. 
By \cite[Remark 4.28, Theorem 5.15 and Corollary 5.16]{HMQWZ}, we have 
$$\BW(X,\D)=e^{\BH(X,\D)},$$
and the two functionals have the same unique quasi-monomial minimizer.
\end{remark}
%we have $\mu_{X,\D}(\cF_v)\le A_{X,\D}(v)$, and hence $e^{\BH_{X,\D}(v)}\le \BW_{X,\D}(v)$. The equality holds if and only if $v$ is weakly special (i.e., if there exists a $\bQ$-complement $\Gamma$ of $(X,\D)$ such that $v\in \LC(X,\D+\Gamma)$ ). Moreover, \cite[Theorem 1.1 and Theorem 5.7]{HMQWZ} imply that $\BH(X,\D)$ is approximated by weakly special valuations, and has a unique quasi-monomial minimizer $v_0$. Hence $$\BH(X,\D)=\log(\BW(X,\D)),$$ and these two invariants have exactly the same unique minimizer $v_0$. 

\begin{remark}\label{rmk. H-invariant}
    Our definition of weighted volume is $n!$ times that of \cite{SZ24} due to a different convention of DH measures. If $Z$ is a point (hence $(X,\D)$ is a log Fano pair), we have 
    $$\BW(X,\D)=(-K_X-\D)^n\cdot e^{h(X,\D)},$$
    where $h(X,\D)$ is the $H$-invariant of a log Fano pair as in \cite{HL20} (note that $h(X,\D)=0$ if and only if $(X,\D)$ is K-semistable). 
    If $f$ is the identity map and $f:X\cong Z$, we have $$\BW(X,\D;o)=n!\frac{e^n}{n^n}\cdot \hvol(o,X,\D).$$
\end{remark}
We can also define the weighted volume of a weak log Fano fibration germ by passing to the relative anti-canonical model. We will frequently use the following local-to-global comparison, which is stated in \cite[(6.3)]{SZ24}.
\begin{thm}[{\cite[Theorem 4.30]{HMQWZ}}]\label{Theorem. local-to-global inequality}
    Let $f:(X,\D)\to Z\ni o$ be a weak log Fano fibration germ of dimension $n$. For any closed point $x\in f^{-1}(o)$, we have the following local-to-global estimate: $$\BW(X,\D)\le n!\frac{e^n}{n^n}\cdot \hvol(x,X,\D).$$
\end{thm}
\begin{proof}
    The proof of \cite[Theorem 4.30]{HMQWZ} for log Fano fibration germs applies without change to weak log Fano fibration germs.
\end{proof}
\subsection{Torus actions and polarized log Fano fibration germs}
Let $f:(X,\D)\to Z\ni o$ be a log Fano fibration germ. Assume that $(X,\D)$ admits a {\it good} $\IT$-action, that is, the $\IT$-action is effective on $(X,\D)$, preserves $f^{-1}(o)$, and the closure of any $\IT$-orbit intersects $f^{-1}(o)$. Then it induces a good $\IT_0$-action on $o\in Z$ in the sense of \cite[Definition 2.12]{LX18} such that $f$ is equivariant with respect to the torus actions.

%Choose $l_0\in \bZ_{>0}$ such that $l_0(K_X+\D)$ is a Weil divisor. We have a canonical weight decomposition on $R=\oplus_{m\in l_0\bN}R_m$
Let $M_0\seq M$ be the weight lattices of $\IT_0$ and $\IT$, respectively, and let $\pi:N_\bR\to N_{0,\bR}$ be the induced map on co-weight spaces. The anticanonical ring admits a {\it canonical weight decomposition}
$$R_0=\bigoplus_{\alpha\in M_0}R_{0,\alpha}, \quad R_m=\bigoplus_{\alpha\in M}R_{m,\alpha}.$$
Since the $\IT_0$-action is good, we have $R_{0,0}=\Ik$. 
Denote by $\Gamma_0=\{\alpha\in M_0\,|\, R_{0,\alpha} \neq 0 \}$. Then the {\it Reeb cones} are defined by
\begin{eqnarray*}
    \Reeb(Z,\IT_0)&:=&\{\xi\in N_{0,\bR}\,|\, \la\alpha,\xi\ra>0, \forall \, \,0\neq \alpha\in \Gamma_0\},\\
\Reeb(X,\IT)&:=&\{\xi\in N_\bR\,|\,\la\alpha,\xi\ra>0, \forall \,\,0\neq \alpha\in \Gamma_0 \}=\pi^{-1}(\Reeb(Z,\IT_0)).
\end{eqnarray*}
In particular, if $Z$ is a point, then $\reeb(X,\IT)=N_\bR$.

Let $\xi\in \Reeb(X,\IT)$. We say that $f:(X,\D;\xi)\to Z\ni o$ is a {\it polarized log Fano fibration germ} with a good $\IT$-action. 
Moreover, we have a $\IT$-invariant quasi-monomial valuation $\wt_\xi\in\Val^{\IT,*}_{X,o}$ (\cite[Definition 2.26]{HMQWZ}). For any nonzero $s\in R_{m,\alpha}$, we have
$$\wt_\xi(s)=\langle\alpha,\xi\rangle+mA_{X,\D}(\wt_\xi).$$

We will use the following definition of K-semistablity for polarized log Fano fibration germs. For other equivalent characterizations, see \cite[Theorem 6.13]{HMQWZ}.
\begin{defi}\label{Definition. k-ss pol FFG}
    We say that a polarized log Fano fibration germ $(X,\D;\xi)\to Z\ni o$ is {\it K-semistable} if $$\BW(X,\D)=\BW_{X,\D}(\wt_\xi).$$
\end{defi}

\subsection{Family of fibration germs and boundedness}
In this subsection, we introduce several notions of boundedness of log Fano fibration germs, following \cite{XZ24}, \cite{HLQ23}, and \cite{HQZ25}.
\begin{defi}\rm We say that $(\cX,\cD)\to\cZ$ is a {\it family of fibrations} over a finite type $\cB$ if:
\begin{enumerate}
    \item both $\cX$ and $\cZ$ are flat over $\cB$, $\cX$ and $\cB$ are normal, $\cX\to\cZ$ is a fibration,
    \item for any closed point $b\in \cB$, $\cX_b$ and $\cZ_b$ are connected and normal,
    \item $\cD\ge 0$ is a $\bQ$-divisor on $\cX$ whose support does not contain any fibre $\cX_b$ of $\cX\to \cB$,
\end{enumerate}

We say that $(\cX,\cD)\to \cZ$ is a {\it $\bQ$-Gorenstein family of log Fano fibrations} over a finite type base $\cB$ if:
\begin{enumerate}
    \item $(\cX,\cD)\to \cZ$ is a family of fibrations over $\cB$,
    \item $-(K_{\cX/\cB}+\cD)$ is $\bQ$-Cartier and ample over $\cZ$, and
    \item $(\cX_b,\cD_b)$ is klt for any closed point $b\in \cB$.
\end{enumerate} In particular, $(\cX_b,\cD_b)\to \cZ_b$ is a log Fano fibration for every closed point $b\in \cB$. Moreover, if $\cZ\to \cB$ is affine and admits a section $\cB\seq\cZ$, we say that $(\cX,\cD)\to \cZ \supseteq \cB$ is a {\it $\bQ$-Gorenstein family of log Fano fibration germs} over $\cB$.
\end{defi}

\begin{defi} \rm
    A {\it test configuration} of a fibration germ $f:(X,\D)\to Z\ni o$ consists of a test configuration $(\cX,\cD)\to \IA^1$ of the pair $(X,\D)$ and a $\IG_m$-equivariant fibration $\tilde{f}:(\cX,\cD)\to \cZ$ over $\IA^1$, where $\cZ\to \IA^1$ is a test configuration of $o\in Z$, such that $\tilde{f}|_{\cX_t}=f$ for all $0\neq t\in \IA^1$. 

    A test  configuration $(\cX,\cD)\to \cZ$ of a log Fano fibration germ $f:(X,\D)\to Z\ni o$ is called {\it special} if $(\cX,\cX_0+\cD)$ is plt, $\cZ_0$ is normal and $-(K_\cX+\cD)$ is ample over $\cZ$. In this case $(\cX_0,\cD_0)\to \cZ_0\ni o_0$ is also a log Fano fibration germ and we call it a {\it special degeneration} of $(X,\D)\to Z\ni o$.
\end{defi}
%For the definition of {\it special test configuration} of a log Fano fibration germs, we refer to \cite[Defnition 2.24]{HQZ25}. Let $(\cX,\cD)\to \cZ$ is a special test configuration of a log Fano fibration germ $(X,\D)\to Z\ni o$. Then the centre fibre $(\cX_0,\cD_0)\to \cZ_0\ni o_0$ is also a log Fano fibration germ and we call it a {\it special degeneration} of $(X,\D)\to Z\ni o$.

\begin{defi}\label{Definition. Special boundedness}\rm  
We say that a set $\cS$ of log Fano fibration germs is {\it specially bounded} if there exist finitely many $\bQ$-Gorenstein families of log Fano fibration germs $(\cX_i,\cD_i)\to \cZ_i\supseteq \cB_i$ over irreducible bases $\cB_i$ of finite type, such that any log Fano fibration germ $(X,\D)\to Z\ni o$ in $\cS$ admits a special degeneration isomorphic to $(\cX_{i,b},\cD_{i,b})\to \cZ_{i,b}\ni b$, for some $i$ and some $b\in \cB_i$.

A set $\cS$ of log Fano fibration germs is said to be {\it log bounded up to special degeneration} if there exsits finitely many families of fibration germs $(\cX_i,\cD_i)\to \cZ_i$ over irreducible bases $\cB_i$ of finite type with the following property.
After possibly shrinking $Z$ around $o$, every $(X,\D)\to Z\ni o$ in $\cS$ admits a special degeneration $(X_0,\D_0)\to Z_0\ni o_0$ such that 
$$\bigl((X_0,\Supp(\D_0))\to Z_0\ni o_0 \bigr)\cong \bigl((\cX_{i,b},\Supp(\cD_{i,b}))\to \cZ_{i,b}\ni b \bigr)$$ 
for some $i$ and some closed point $b\in \cB_i$.
\end{defi}

Finally, we introduce the notion of boundedness of polarized log Fano fibration germs, following \cite[Definition 2.16]{XZ24}.
\begin{defi}\label{Definition. Boundedness of polarized FFG}\rm We say that a set $\cS$ of polarized log Fano fibration germs is {\it bounded} if there exist finitely many $\bQ$-Gorenstein families of log Fano fibration germs $(\cX_i,\cD_i)\to \cZ_i\supseteq \cB_i$ over irreducible bases $\cB_i$ of finite type, each with a fiberwise good $\bT_i$-action for an algebraic torus $\bT_i$, such that every $f:(X,\D,\xi)\to Z\ni o$ in $\cS$ is isomorphic to $(\cX_{i,b},\cD_{i,b},\xi_{i,b})\to \cZ_{i,b}\ni b$ for some $i$, $b\in\cB_i$ and some $\xi_{i,b}\in \reeb(\cX_{i,b},\bT_i)$.
\end{defi}

\section{Special boundedness of log Fano fibration germs}

\subsection{Special boundedness: finite coefficients case.} We first consider the special boundedness of log Fano fibration germs with boundary coefficients belong to a fixed finite set of rational numbers.

\begin{thm} \label{Theorem. special bdd finite coeff case} Let $n\in \bZ_{>0}, \epsilon>0$, and let $I\seq [0,1]\cap \bQ$ be a finite set. Let $\cS$ be the set of log Fano fibration germs $(X,\D)\to Z\ni o$ with $\dim X=n$, $\Coeff(\D)\seq I$ such that $\BW(X,\D)\ge \epsilon$. Then $\cS$ is specially bounded (Definition \ref{Definition. Special boundedness}).
\end{thm}

To prove Theorem \ref{Theorem. special bdd finite coeff case}, we first recall the relative cone construction. 
Let $f: (X, \D)\to Z\ni o$ be a log Fano fibration germ, $l_0$ be a positive integer such that $l_0\D$ has integral coefficients. Then $L = -l_0(K_X+\D)$ is an $f$-ample $\IQ$-Cartier Weil divisor. Let 
$$ C=C(X,L)=\Spec \oplus_{j\in \IN } H^0(X, \CO_X(jL)) \to Z$$ 
be the associated relative cone, and 
$$\tilde{C} = \tilde{C}(X,L)= \Spec_X\oplus_{j\in \IN}\CO_X(jL) \to X$$ be the total space of $L^{-1}$. Then we have the following commutative diagram: 
\begin{equation*}
\label{Eqnarray. Relative cone diagram}
\begin{tikzcd}
    E\arrow[hook]{r} \arrow{d} &\tilde{C}\arrow{d}{\varphi}\arrow{r}{\pi} &X\arrow{d}{f} \arrow[bend left]{l}{\tau} \\
    F \arrow[hook]{r} &C\arrow{r}{g} & Z\arrow[bend left]{l}{\sigma}, 
\end{tikzcd}
\end{equation*}
where $E=\tau(X)$ and $ F=\sigma(Z)$ are the zero sections of $\pi$ and $g$ respectively. We denote the closed point $\sigma(o)$ by $p \in C$ as the vertex of $C$. Let 
\begin{eqnarray*}
\label{Eqnarray. D_C l_0}
\D_C\coloneqq \varphi_*\pi^*\D =
\left\{ \begin{array}{ll}
        \pi^*\D+(1-l_0^{-1})F, &\text{if $f$ is birational},\\
        \pi^*\D, &\text{if $f$ is of fiber type,}
\end{array} \right. 
\end{eqnarray*} 
where $\pi^*\D$ is well-defined since $\pi^*:\Cl(X)\cong \Cl(\tilde{C})$ is an isomorphism by \cite[Lemma 2.6]{HQZ25}. Then $p\in (C,\D_C)$ is a {\it relative cone} over $(X,\D)\to Z\ni o$.

Let $R_j=R_j(L)=H^0(X,\CO_X(jL))$ and $R=\oplus_{j\in\IN} R_j$. Let $\rho$ be the co-weight vector on $C$ reading the $j$-grading of the weight decomposition $R=\oplus_{j\in\IN} R_j$. For any $v\in \Val_{X,o}^*$ and $b> 0$, we have $w = v_{b\rho} \in \Val_{C,o}$ defined by 
$$w(s) = v(s)+bj \text{ for any } s\in R_j.$$

\begin{rmk} \rm 
Let $\hat{\rho} = l_0 \rho$ be the co-weight vector on $C$ reading the grading $m=l_0j$ in $R=\oplus_{m\in l_0 \IN} H^0(X,-m(K_X+\D))$. We have 
$$w(s) = v(s) + Bm \text{ for any } s\in  H^0(X,-m(K_X+\D)) = \tR_m, $$
where $B=bl_0^{-1}$ and $w=v_{b\rho}=v_{B}\hat{\rho}$ is the $B$-twist of $v$ with respect to $\hat{\rho}$. Moreover 
$A_{C,\D_C}(\hat{\rho}) = 1, A_{C,\D_C}(\rho) = l_0^{-1}$.
\end{rmk}
 
\begin{lem}\label{Lemma. vol of the induced cone valuation}Let $\DH_v$ be the DH-measure of $v$ with respect to $-(K_X+\D) = l_0^{-1}L$. Under the above notation, we have
\begin{eqnarray*}
\vol_C(w) = l_0^{-1} \int_0^{+\infty} \frac{\DH_v(\dif x)}{(x+l_0^{-1}b)^{n+1}}. 
\end{eqnarray*} 
\end{lem}
\begin{proof}
We set $\vol_L(v;x) =\lim_{j\to \infty}\frac{\ell(R_j/\CF_v^{jx}R_j)}{j^n/n!}$. % as in \cite[Definition 4.1]{HMQWZ26}. 
Since $R_j = H^0(X, -jl_0(K_X+\D)) = \tilde{R}_{l_0j}$, we have 
$$\vol_L(v;x) = \lim_{j\to \infty} \frac{\ell(\tilde{R}_{l_0j}/\CF_v^{l_0j(xl_0^{-1})}\tilde{R}_{l_0j})}{(l_0j)^n/n!} l_0^n = \vol(v; xl_0^{-1}) l_0^n, $$ 
where $\vol(v; y) = \vol_{-(K_X+\D)}(v;y) = \vol_{l_0^{-1}L}(v;y)$ is defined as in \cite[Definition 4.1]{HMQWZ}. Let $\fa_t(w)=\{f\in R\,\,|\,\, w(f)\ge t\}$ be the ideal sequence associated to $w$ for $t\in\bR$.
For $q\in \bN$, since $w(f)\ge q$ if and only if $v(f)\ge q-bj$, we have $\fa_q(w)\cap R_j=\CF_v^{q-bj} R_j$. Note that $R_j/\CF_v^{q-bj} R_j \ne 0$ only if $q-bj > 0$, we obtain that
$$R/\fa_q(w) \cong \bigoplus_{0\le j< \frac{q}{b}} R_j/\CF_v^{q-bj} R_j. $$
Therefore, 

\begin{eqnarray*}
\label{}
\frac{\ell(R/\fa_q(w))}{q^{n+1}/(n+1)!} 
&=& \frac{(n+1)!}{q^{n+1}}\sum_{0\le j<\frac{q}{b}} \frac{\ell(R_j/\CF_v^{q-bj} R_j)}{j^n/n!} \cdot  \frac{j^n}{n!} \\
&=& (n+1) \sum_{0\le \frac{j}{q} <\frac{1}{b}} \frac{\ell(R_j/\CF_v^{(\frac{q}{j} -b)j} R_j)}{j^n/n!}\cdot \big(\frac{j}{q}\big)^n \cdot \frac{1}{q} \\
&=& (n+1) \sum_{0\le x <\frac{1}{b},\, x\in \frac{1}{q}\IZ} \frac{\ell(R_{x q}/\CF_v^{(\frac{1}{x} -b)(xq)} R_{x q})}{(x q)^n/n!}\cdot x^n \cdot \frac{1}{q} \\
%&\sim& (n+1) \sum_{0\le \rho <\frac{1}{b}, \rho\in \frac{1}{t}\IZ} \vol_L(v; \frac{1}{\rho}- b)\cdot \rho^n \cdot \frac{1}{t} \\
&\rightarrow& (n+1) \int_0^{\frac{1}{b}} \vol(v; \frac{1}{l_0x}- bl_0^{-1})\cdot (l_0x)^n \dif x,  
\end{eqnarray*} 
as $q\to \infty$. Hence
\begin{eqnarray*}
\label{}
\vol_C(w)
&=& (n+1) \int_0^{\frac{1}{b}} \vol(v; \frac{1}{l_0x}- bl_0^{-1})\cdot (l_0x)^n \dif x \\
%&=& (n+1) \int_0^{\frac{1}{b}} \int_0^{+\infty} 1_{\{x<\frac{1}{\rho} - b\}} \DH_{L,v}(\dif x) \cdot \rho^n \dif \rho  \\
%&=& (n+1) \int_0^{+\infty} \int_0^{\frac{1}{b}} 1_{\{\rho<\frac{1}{x+b}\}} \rho^n \dif \rho \DH_{L,v}(\dif x) \\
&=& l_0^{-1}\int_0^{+\infty} \frac{1}{(t+bl_0^{-1})^{n+1}} \DH_{v}(\dif t), 
\end{eqnarray*} 
by variable changing $l_0 x = \frac{1}{t+bl_0^{-1}}$ and integration by parts. 
\end{proof}

\begin{thm}
\label{Theorem. hvol(C) ge l_0^-1 W(X)}
Let $f: (X, \D)\to Z\ni o$ be a log Fano fibration germ of dimension $n$, and $l_0$ be a positive integer such that $l_0\D$ has integral coefficients. Let $L = -l_0(K_X+\D)$ and $p\in (C,\D_C)$ be the associated relative cone. Then 
\begin{eqnarray*}
 \hvol(p, C, \D_C) \ge l_0^{-1} \BW(X,\D). 
\end{eqnarray*}
Moreover, equality holds if and only if $Z$ is a point and $(X,\D)$ is K-semistable.
\end{thm}
\begin{proof}
For any $v\in \Val_{X,o}^*$ and $b>0$, we set $w=v_{b\rho}$, $A=A_{X,\D}(v)$ and $B=l_0^{-1}b$, where $\rho$ is the co-weight vector on $C$ reading the $j$-grading of $R=\oplus_{j\in\IN}H^0(X,\CO_X(jL))$. Then $A_{C,\D_C}(w) = A+B$. We make the following rescaling of $v$: 
$$v\mapsto av, \,\,\, a:=a(v,b)=\frac{n+1}{A+B}. $$
Let $y=\frac{x+B}{A+B}$. 
Since $\log(y)\le y-1$, we have $e^{(n+1)(1-y)}\le y^{-(n+1)}$, that is, 
$$e^{a(A-x)} = e^{(n+1)(1-\frac{x+B}{A+B})} \le \big(\frac{A+B}{x+B}\big)^{n+1}. $$
Hence 
\begin{eqnarray*}
\BW_{X,\D}(av)
=\int_0^{+\infty} e^{a(A-x)}\DH_v(\dif x)
&\le& \int_0^{+\infty} \big(\frac{A+B}{x+B}\big)^{n+1} \DH_v(\dif x) \\
&=& A_{C,\D_C}(w)^{n+1} \cdot l_0 \vol_C(w) 
\,\,\,=\,\,\, l_0 \hvol_{C,\D_C}(w). 
\end{eqnarray*}
By \cite[Corollary 1.2]{XZ20}, the minimizer of $\hvol_{C,\D_C}$ is $\IG_m$-equivariant. We conclude by $\BW(X,\D)\le \inf_{v,b} \BW_{X,\D}(a(v,b) v) \le l_0 \inf_{v,b} \hvol(v_{b\rho}) = l_0\hvol(p, C,\D_C)$, where the last equality follows since any $w\in\Val_{C,p}^{\IG_m,*}$ is of the form $v_{b\rho}$ for some $v\in \Val_{X,o}^*$ and $b>0$ (see \cite[Proposition 3.3]{HMQWZ}). 

Suppose the equality holds. Let $w=v_{b\rho}$ be a minimizer of the normalized volume function of $p\in (C,\D_C)$. Since $\log(y)<y-1$ for $y\neq 1$, the above argument implies that $\DH_v$ is supported at $A_{X,\D}(v)$. Thus for any $t>0$, we have 
$$\BW_{X,\D}(tv)=\int_0^{+\infty}e^{t(A_{X,\D}(v)-x)}\DH_v(\dif x)=\BW(X,\D).$$
By the uniqueness of the weighted volume minimizer, $v$ is trivial. Consequently, $Z$ is a point and $(X,\D)$ is K-semistable (see Remark \ref{rmk. H-invariant}). Conversely, taking $v$ to be the trivial valuation gives the desired equality.
\end{proof}

\begin{proof}[Proof of Theorem \ref{Theorem. special bdd finite coeff case}]
    The proof is essentially the same as the one of \cite[Theorem 4.5]{HQZ25}. We sketch here for the reader's convenience. Choose $l_0\in \bZ_{>0}$ such that $I\seq \frac{1}{l_0}\bN$. Let $f:(X,\D)\to Z\ni o$ belongs to $\cS$. Let $p\in (C,\D_C)$ be the relative cone over $(X,\D)$ with respect to $L=-l_0(K_X+\D)$, which carries a natural $\mathbb{G}_m$-action. By Theorem \ref{Theorem. hvol(C) ge l_0^-1 W(X)}, we have $\hvol(p,C,\D_C)\ge l_0^{-1}\epsilon$.

    By the stable degeneration Theorem \cite[Theorem 1.2]{XZ22} (see also \cite[Theorem 2.21]{HQZ25}), there exists a $\bQ$-Gorenstein family $\cB\seq (\cC,\cD_\cC)\to \cB$ of klt singularities, with a torus $T$-action over $\cB$, such that $p\in (C,\D_C)$ admits a $\mathbb{G}_m$-equivariant special degeneration to $b\in (\cC_b,\cD_{\cC,b})$ for some $b\in \cB$. 
    By specializing the $\mathbb{G}_m$-action to $b\in (\cC_b,\cD_{\cC,b})$, we get a one-parameter subgroup of $\bT_b$. We may assume that $\bT=\bT_i\times \cB$ for some torus $\bT_i$ on each connected component $\cB_i$ of $\cB$. 
    By \cite[Lemma 2.17 and 2.18]{HQZ25}, we see that there are only finitely many one-parameter subgroups of $\bT_i$ that are possibly induced by the above construction. 
    Thus, \cite[Lemma 4.12]{HQZ25} implies that $(X,\D)\to Z\ni o$ specially degenerates to the log Fano fibration germ $(\cC_b\backslash \cC_b^{\mathbb{G}_m},\cD_b\backslash \cD_b^{\mathbb{G}_m})/ \mathbb{G}_m\to \cC_b/\!\!/ \mathbb{G}_m\ni o_b$, where $o_b$ is the image of $b\in \cC_b$ in the GIT quotient. Since there are only finitely many $\IG_m$-actions to consider, these quotients form finitely many $\bQ$-Gorenstein families of log Fano fibration germs, which complete the proof.
\end{proof}

\begin{remark} Theorem \ref{Theorem. special bdd finite coeff case} also follows
from the stable degneration theorem of log Fano fibration germs \cite[Theorem 1.1]{HMQWZ} and the boundedness result Theorem \ref{Theorem. Boundedness of K-ss FFG}. To realize the stable degeneration of $(X,\D)\to Z\ni o$ induced by the $\BH$-minimizer $v_0$ as a special test configuration, we can choose a nearby divisorial valuation $v\in \Val^*_{X,o}$ and use the argument of \cite[Lemma 2.10]{LX18}.
\end{remark}

\subsection{Special boundedness: general case.} In this section, we prove Theorem \ref{Theorem. special boundedness: general case}. Our strategy is to round up the coefficients of the boundary $\D$ into a fixed finite set and then apply Theorem \ref{Theorem. special bdd finite coeff case}. Since rounding up may destroy the relative ampleness of $-(K_X+\D)$, we first show in Proposition \ref{Proposition. bound pe-threshold} that $-(K_X+(1+\delta)\D)$ remains big over $Z$ for some uniform $\delta>0$. Proposition \ref{Proposition. round up to finite coefficient set} then allows us to choose the rounded boundary $\D^+$ so that Theorem \ref{Theorem. special bdd finite coeff case} applies to the ample model of $-(K_X+\D^+)$ over $Z$.

\begin{prop}\label{Proposition. bound pe-threshold} Fix $n\in \bZ_{>0}$ and $\eta, \epsilon>0$. There exists $\delta\in \bQ_{>0}$ depending only on $n, \eta$ and $\epsilon$, such that for any $n$-dimensional $\bQ$-factorial weak log Fano fibration germ $f:(X,\D)\to Z\ni o$ satisfying $$\Coeff(\D)\ge \eta,\quad \BW(X,\D)\ge \epsilon,$$ the divisor $-(K_X+(1+\delta)\D)$ is big over $Z$.
\end{prop}
\begin{proof}Let $F$ be a general fibre of $f$, with boundary $\D_F$ defined by adjunction. We may assume that $r=\dim F>0$. By Theorem \ref{Theorem. local-to-global inequality}, for any $x\in f^{-1}(o)$, we have $\hvol(x,X,\D)\ge \frac{n^n}{n!e^n}\epsilon$.By \cite[Theorem 6.13]{LLX18}, $(X,\D)$ is $\epsilon'$-lc in a neighborhood of $f^{-1}(o)$, for some $\epsilon'>0$ depending only on $n,\epsilon$. Therefore, $(F,\D_F)$ is $\epsilon'$-lc weak log Fano. Since $\Coeff(\D)\ge \eta$, it implies that $(F,\Supp (\D_F))$ belongs to a log bounded family (\cite[Theorem 1.1]{Bir21}).

Write $F=f^{-1}(z)$ for a general closed point $z\in Z$. Passing to the ample model and applying \cite[Corollary 5.18]{HMQWZ}, we obtain $\BW(X,\D,z)\ge \BW(X,\D)\ge \epsilon$. Lemma \ref{Lemma. comprasion of general fibre volume and weighted volume} therefore gives $$\vol(L_F)\ge \epsilon'',\quad L_F:=-(K_F+\D_F),$$ 
for some $\epsilon''>0$ depending only on $n,\epsilon$. 

By log boundedness of $(F,\Supp(\D_F))$, we may choose a very ample divisor $A$ on $F$ and an integer $d>0$ depending only on $n,\eta, \epsilon$, such that $A^r\le d$, both $A-\D_F$ and $A-L_F$ are nef divisors. Thus $L^{r-1}_F\cdot A\le A^r\le d.$ Choose a rational number $0<\delta<\min\{1,\frac{\epsilon''}{2nd}\}$. It imples that $$L^r_F> r\delta L^{r-1}_F\cdot A.$$ 
By \cite[Theorem 2.2.15]{Positivity1}, $L_F-\delta A$ is a big divisor, and hence so is $$-(K_F+(1+\delta)\D_F)=(L_F-\delta A)+\delta (A-\D_F)$$ is big. Since $F$ is a general fibre, $-(K_X+(1+\delta)\D)$ is big over $Z$.
    
\end{proof}

The following lemma is used in the above proof, see also \cite[Lemma 2.6]{Oda26}.
\begin{lem}\label{Lemma. comprasion of general fibre volume and weighted volume} Let $f:(X,\D)\to Z\ni o$ be a weak log Fano fibration germ of dimension $n$, and relative dimension $r>0$. Suppose that $o\in Z$ is a smooth point, $f$ is flat over $o$, and the fibre $F=f^{-1}(o)$ is normal integral satisfying $F\not\subset \Supp \D$. Then $$\vol(-(K_F+\D_F))\ge \frac{r!}{n!e^{n-r}}\BW(X,\D),$$ where $\D_F$ is defined by adjunction.
\end{lem}
\begin{proof}
    We may assume that $\dim Z=s>0$. Let $L=-(K_X+\D)$. Let $\fm\seq \cO_{Z,o}$ be the maximal ideal of $o$, and set $I=\fm\cO_X$ be the ideal of $F$. Let $v\in \Val^*_{X,o}$ be the divisorial valuation obtained by blowing-up $F$. Since $X$ is smooth at the generic point of $F$ and $\eta_F\neq \Supp\D$, we have $A_{X,\D}(v)=s.$

    For sufficiently divisible $m>0$, write $R_m=H^0(X,mL)$. Consider the filtration $\cF^\lambda_v R_m$ induced by $v$. Since $f$ is flat over the smooth point $o$, we have $$\gr_I\cO_X\cong \cO_F[t_1,...,t_s].$$
    It follows that $\fa_q(v)=I^q$ for all $q\in \bZ_{>1}$. Hence 
    $$\cF^q_v R_m=H^0(X,\cO_X(mL)\otimes I^q),\quad q\in \bZ_{>1}.$$  
    Note that $(X,\D)$ is klt, and $L$ is big and nef over $Z$. For every $i>0$ and any sufficiently divisible $m>0$, relative Kawamata-Viehweg vanishing gives $R^if_*\cO_X(mL)=0.$
    Cohomology and base change implies that $f_*\cO_X(mL)$ is locally free near $o$, of rank $h^0(F,mL|_F)$, and that, for every $q\ge1$.  $$R_m/\CF^q_v R_m\simeq R_m/\mathfrak{m}^q R_m.$$ Consequently, $$\ell(R_m/\cF^q_v R_m)=h^0(F,mL|_F)\ell (\cO_{Z,o}/\mathfrak{m}^q).$$
    Since $o\in Z$ is a smooth point and $L|_F$ is big and nef, we have $$h^0(F,mL|_F)=\frac{\vol(L|_F)}{r!}m^r+O(m^{r-1}), \,\,\, \ell(\cO_{Z,o}/{\fm}^q)=\frac{q^s}{s!}+O(q^{s-1}).$$
    Taking $q=\lceil mt \rceil$, we obtain, for $x>0$, $$\vol(v;x)=\lim_{m\to\infty}\frac{\ell(R_m/\cF^{mx}_v R_m)}{m^n/n!}=\frac{n!}{r!s!}\vol(L|_F)x^s.$$ 
    Thus the associated DH-measure is $\DH_v(\dif x)=\frac{n!}{r!(s-1)!}\vol(L|_F)x^{s-1}\dif x$. Thus, $$\BW_{X,\D}(v)=\int_0^\infty e^{A_{X,\D}(v)-x}\DH_v(\dif x)=\frac{n!e^s\vol(L|_F)}{r!(s-1)!}\int_0^\infty e^{-x}x^{s-1}\dif x=\frac{n!e^s}{r!}\vol(L|_F).$$
    The assertion follows from $L|_F=-(K_F+\D_F)$ and $\BW(X,\D)\le \BW_{X,\D}(v)$.
\end{proof}

We need the following proposition, which is a birational version of Theorem \ref{Theorem. local-to-global inequality}.
\begin{prop}\label{Proposition. birational-version local-to-global inequality}
   Let $f:(X,\D)\to Z\ni o$ be a weak log Fano fibration germ of dimension $n$. Let $\phi:X\dasharrow Y$ be a birational contraction over $Z$, and set $\D_Y=\phi_*\D$. Assume that $K_Y+\D_Y$ is $\bQ$-Cartier. Then $(Y,\D_Y)$ is klt and, for every closed point $y\in Y$ lying over $o$,  we have: $$\BW(X,\D)\le n!\frac{e^n}{n^n}\widehat{\vol}(y,Y,\D_Y).$$  
\end{prop}
\begin{proof}
    We argue as in the proof of \cite[Theorem 4.30]{HMQWZ}. Let $L=-(K_X+\D), L_Y=-(K_Y+\D_Y)$. By the negativity lemma, $(Y,\D_Y)$ is klt. Fix $v\in \Val^*_{Y,y}$, then $v$ has a centre in $f^{-1}(o)$, and the negativity lemma gives $$d:=A_{Y,\D_Y}(v)-A_{X,\D}(v)\ge 0.$$ 
    For sufficiently divisible $m>0$, there is a natural injection $R_m=H^0(X,mL) \hookrightarrow H^0(Y,mL_Y)$. If $s_Y$ is the image of $s\in R_m$, then $v(s_Y)=v(s)+md$. Let $\mathfrak{a}_\lambda(v)=\{g\in \cO_{Y,y}\,|\, v(g)\ge \lam\}$ be the ideal sequence associated to $v$ for $\lambda\in \bR$. 
    For any $t\ge 0$, the injection induces a map $R_m \to \cO_{Y,y}/ \mathfrak{a}_{m(t+d)}(v)$. Note that the kernel of this map is $\cF_v^{mt}R_m$. Therefore we have an injection $$R_m/\cF^{mt}_v R_m\hookrightarrow \cO_{Y,y}/\mathfrak{a}_{m(t+d)}(v).$$ 
Taking length, multiplying $n!/m^n$ and letting $m\to \infty$, we get $$\vol(v;t)\le (t+d)^n\cdot \vol_{Y,y}(v).$$ Since $\vol(a\cdot v;t)=\vol(v;t/a)$ for any $a>0$, we have
    \begin{eqnarray*}
        \BW(X,\D)\le \BW_{X,\D}(av)&=&e^{aA_{X,\D}(v)}\int_0^\infty e^{-t}\DH_{av}(\dif t)\\
        &=&e^{aA_{X,\D}(v)}\int_0^\infty e^{-t}\vol(v;t/a)\dif t\\
        &\le& e^{aA_{X,\D}(v)}\vol_{Y,y}(v)\int_0^\infty e^{-t}(t/a+d)^n \dif t\\
        &\le& \frac{n!e^{aA_{Y,\D_Y}(v)}}{a^n}\vol_{Y,y}(v).
    \end{eqnarray*}
  Note that the function $h(a)=e^{aA_{Y,\D_Y}(v)}/a^n$ is minimized by $a=n/A_{Y,\D_Y}(v)$. Thus $$\BW(X,\D)\le n!\frac{e^n}{n^n}\cdot A_{Y,\D_Y}(v)^n\vol_{Y,y}(v).$$      
    We conclude by taking infimum over $v\in \Val^*_{Y,y}$.
\end{proof}

The following proposition is inspired by \cite[Theorem 4.8]{Zhuang23a}, and is the key ingredient in the proof of Theorem \ref{Theorem. special boundedness: general case}.

\begin{prop}\label{Proposition. round up to finite coefficient set}
Let $n\in \bZ_{>0}$ and $\eta, \epsilon>0$. Then there exists an $N\in \bZ_{>0}$ depending only on $n, \eta$ and $\epsilon$ satisfying the following. Let $f:(X,\D)\to Z\ni o$ be an $n$-dimensional $\bQ$-factorial weak log Fano fibration germ such that $\Coeff(\D)\ge \eta$ and $\BW(X,\D)\ge \epsilon$. After possibly shrinking $Z$ around $o$, there exists a $\bQ$-divisor $\D^+\ge \D$, such that 
\begin{enumerate}
    \item $N\D^+$ is integral, $(X,\D^+)$ is klt,
    \item $-(K_X+\D^+)$ is big over $Z$. Moreover, if $\phi:(X,\D^+)\dasharrow (Y,\D_Y^+)$ is the ample model of $-(K_X+\D^+)$ over $Z$, then $g:(Y,\D^+_Y)\to Z\ni o$ is a log Fano fibration germ with $\BW(Y,\D_Y^+)\ge 2^{-n}\epsilon$.
\end{enumerate}
\end{prop}

\begin{proof}By Proposition \ref{Proposition. birational-version local-to-global inequality} and \cite[Theorem 3.1]{Zhuang23a}, there exists some $c>0$ depending only on $n,\epsilon$, such that for every birational contraction $(X,\D)\dasharrow (X',\D')$
over $Z$, with $\bQ$-factorial $X'$, we have
 $$\lct_{x'}(X',\D';\D')\ge c\cdot\hvol(x',X',\D')\ge c\frac{n^n}{n!e^n}\epsilon$$  
 for every closed point $x'$ over $o$. Choose $\delta\in \bQ_{>0}$ depending only on $n, \eta, \epsilon$
as in Proposition \ref{Proposition. bound pe-threshold} , strictly smaller than this uniform lower bound. Since $X$ is $\bQ$-factorial and of Fano type over $Z$, we may run a $-(K_X+(1+\delta)\D)$-MMP over $Z$, terminating at a good minimal model. Denote it by $f':(X',(1+\delta)\D')\to Z\ni o$. 
Thus after possibly shrinking $Z$ around $o$, we may assume that $(X',(1+\delta)\D')$ is a klt pair.

Note that $-(K_{X'}+(1+\delta)\D')$ is semiample over $Z$. By Bertini's theorem, we may choose an effective $\bQ$-divisor $\Ga'\ge (1+\delta)\D'$ such that $\Ga'\sim_{\bQ,Z} -K_{X'}$ and $(X',\Gamma')$ is klt. After further shrinking $Z$ around $o$, we may assume that $\Ga'\sim_{\bQ} -K_{X'}$. The negativity of MMP gives an effective $\bQ$-divisor $\Ga\ge (1+\delta)\D$. Moreover, $\Gamma\sim_{\bQ}-K_X$ and $(X,\Gamma)$ is klt. 

Write $\D=\sum_i a_i \D_i$, and set $$N=\left\lceil\frac{2}{\delta\eta}\right\rceil,\,\,\,\,\,\Delta^+=\sum_i \frac{\left\lceil Na_i\right\rceil}{N}\Delta_i, \,\,\,\,\,C=\frac{\D+\Ga}{2}.$$
Then $N\D^+$ is integral, and $$0\le \frac{\left\lceil Na_i\right\rceil}{N}-a_i< \frac{1}{N}\le \frac{\delta\eta}{2}\le \frac{\delta a_i}{2}.$$ 
Consequently, $$\D\le \D^+\le \left(1+\frac{\delta}{2}\right)\D\le C\le \Ga.$$
In particular, $(X,\D^+)$ and $(X,C)$ are klt. Moreover, $-(K_X+C)\sim_{\bQ}-\frac{1}{2}(K_X+\D)$ is big and nef over $Z$, so $$-(K_X+\D^+)=-(K_X+C)+(C-\D^+)$$ is big over $Z$. As $X$ is of Fano type over $Z$, we may take the ample model $\phi: (X,\D^+)\dasharrow (Y,\D^+_Y)$ of $-(K_X+\D^+)$ over $Z$. Put $\Gamma_Y=\phi_*\Gamma$. Since $K_X+\Gamma\sim_{\bQ}0$, the pair $(Y,\Gamma_Y)$ is crepant to $(X,\Gamma)$, hence klt. As $\D^+_Y\le \Gamma_Y$, the pair $(Y,\D^+_Y)$ is also klt. Thus $g:(Y,\Delta^+_Y)\to Z\ni o$ is a log Fano fibration germ.

Define $\BW(X,\D^+):=\BW(Y,\D^+_Y)$. For sufficiently divisible $m>0$, write $$R^+_m=H^0(X,-m(K_X+\D^+)) ,\quad R^+_{Y,m}=H^0(Y,-m(K_Y+\D^+_Y)).$$ For $v\in \Val^*_{X,o}=\Val^*_{Y,o}$, consider the associated filtration $\cF^\lambda_vR_m^+=\{s\in R_m^+\,|\, v(s)\ge \lambda\}$ and $\cF^\lambda_v R^+_{Y,m}=\{s\in R_{Y,m}^+\,|\, v(s)\ge \lambda\}$ on $R_m^+$ and $R^+_{Y,m}$, respectively. Set $d:=A_{X,\D^+}(v)-A_{Y,\D^+_Y}(v).$ By the negativity lemma, $d\ge 0$. Under the natural identification $R_m^+\cong R^+_{Y,m}$, corresponding sections $s$ and $s_Y$ satisfy $v(s)=v(s_Y)+md$. Thus, $$\cF^\lambda_vR_m^+ =\cF^{\lambda-md}_v R^+_{Y,m}.$$ Consequently, for $t\in \bR$,
\begin{eqnarray*}
    \vol_{X,\D^+}(v;t)&:=&\limsup_{m\to\infty}\frac{\ell(R_m^+/\cF^{mt}_vR_m^+)}{m^n/n!}\\
    &=&\limsup_{m\to\infty}\frac{\ell(R_{m,Y}^+/\cF^{m(t-d)}_vR_{Y,m}^+)}{m^n/n!}=\vol_{Y,\D^+_Y}(v;t-d).
\end{eqnarray*}
Thus, for any $v\in \Val^*_{X,o}$, 
\begin{eqnarray*}
    \BW_{Y,\D^+_Y}(v)&=&e^{A_{Y,\smash[t]{\Delta_Y^+}}(v)}\int_0^\infty e^{-t}\vol_{Y,\D^+_Y}(v;t)\dif t\\
    &=& e^{A_{X,\Delta^+}(v)}\int_{\bR} e^{-t}\vol_{Y,\D^+_Y}(v;t-d)\dif t\\
    &=& e^{A_{X,\Delta^+}(v)}\int_{0}^\infty e^{-t}\vol_{X,\D^+}(v;t)\dif t
\end{eqnarray*} 
Define $\BW_{X,\D^+}(v):=e^{A_{X,\Delta^+}(v)}\int_0^{\infty} e^{-t}\vol_{X,\D^+}(v;t)\dif t$. And set $\BW_{X,\Delta^+}(v)=+\infty$ when $A_{X,\D^+}(v)=+\infty$ as the usual case. By the above computation, we have $$\BW(X,\Delta^+)=\inf_{v\in \Val_{X,o}}\BW_{X,\D^+}(v).$$
\begin{claim}\label{Claim. BW(X,D^+) ge BW(X,C)}
$\BW(X,\D^+)\ge \BW(X,C)$.    
\end{claim}
\begin{proof}[Proof of Claim \ref{Claim. BW(X,D^+) ge BW(X,C)}]
    Put $E=C-\D^+\ge 0$, and write $R_{m,C}=H^0(X,-m(K_X+C))$ for sufficiently divisible $m$. The natural injection $R_{m,C}\hookrightarrow R^+_m$ sends a section $s\in R_{m,C}$ to $s^+\in R_m^+$ satisfying $\div(s^+)=\div(s)+mE$. Fix $v\in \Val^*_{X,o}$. For every $t\in \bR$, there is an induced injection $$R_{m,C}/\cF_v^{m(t-v(E))}R_{m,C}\hookrightarrow R_m^+/\cF_v^{mt}R_m^+.$$
    Taking lengths, multiplying by $n!/m^n$ and letting $m\to \infty$, we have $$\vol_{X,\D^+}(v;t)\ge \vol_{X,C}(v;t-v(E)).$$
Since $A_{X,\D^+}(v)=A_{X,C}(v)+v(E)$, we conclude that, 
\begin{eqnarray*}
    \BW_{X,\D^+}(v)&=&e^{A_{X,\D^+}(v)}\int_{\bR}e^{-t}\vol_{X,\D^+}(v;t)\dif t\\
    &\ge& e^{A_{X,\D^+}(v)}\int_{\bR}e^{-t}\vol_{X,C}(v;t-v(E))\dif t\\
    &=& e^{A_{X,C}(v)}\int_{\bR}e^{-t}\vol_{X,C}(v;t)\dif t = \BW_{X,C}(v).
\end{eqnarray*}
Taking the infimum proves the claim.
\end{proof}

It remains to bound $\BW(X,C)$ from below. Recall that $-(K_X+C)\sim_{\bQ}-\frac{1}{2}(K_X+\D)$. Thus for sufficiently divisible $m$, we have  $R_m\cong R_{2m,C}$, under which $\CF^\lambda_v R_m$ identifies with $\CF^\lambda_v R_{2m,C}$ for every $v\in \Val^*_{X,o}$ and every $\lambda\in \bR$.
Thus, we obtain that $$R_{2m,C}/\cF_v^{2mt} R_{2m,C}\cong R_m/\cF^{mt}_{2^{-1}v}R_m,$$
and therefore
\begin{eqnarray*}
    \vol_{X,C}(v;t)&=&\limsup_{m\to\infty}\frac{\ell(R_{2m,C}/\cF_v^{2mt}R_{2m,C})}{(2m)^n/n!}\\
    &=&2^{-n}\limsup_{m\to\infty}\frac{\ell(R_m/\CF^{mt}_{2^{-1}v} R_m)}{m^n/n!}\\
    &=& 2^{-n}\vol_{X,\D}\left(2^{-1}v;t\right).
\end{eqnarray*}
Note that $A_{X,C}(v)=A_{X,\D}\left(\frac{1}{2}v\right)+\frac{1}{2}A_{X,\Gamma}(v)$. We obtain
\begin{eqnarray*}
    W_{X,C}(v)&=&e^{A_{X,C}(v)}\int_{\bR}e^{-t}\vol_{X,C}(v;t)\dif t\\
    &=&2^{-n}e^{\frac{1}{2}A_{X,\Gamma}(v)}\left(e^{A_{X,\D}\left(\frac{1}{2}v\right)}\int_{\bR}e^{-t}\vol_{X,\D}\left(\frac{1}{2}v;t\right)\dif t\right)\\
    &=&2^{-n}e^{\frac{1}{2}A_{X,\Gamma}(v)}\BW_{X,\D}\left(\frac{1}{2}v\right)\ge 2^{-n}\BW(X,\D).
\end{eqnarray*}
The last inequality uses the fact that $(X,\Gamma)$ is klt. Taking the infimum and applying Claim \ref{Claim. BW(X,D^+) ge BW(X,C)}, we conclude $\BW(Y,\D^+_Y)\ge\BW(X,C)\ge 2^{-n}\epsilon$. 
\end{proof}

%\begin{thm}Let $n\in \bZ_{>0}$ and $\epsilon>0$. Let $\cS$ be the set of log Fano fibration germs $f:(X,\D)\to Z\ni o$ with $\dim X=n$, $\Coeff(\D)\ge \epsilon$ and $\BW(X,\D)\ge \epsilon$. Then $\cS$ is log bounded up to special degeneration.\end{thm}
We are ready to prove Theorem \ref{Theorem. special boundedness: general case}.
\begin{proof}[Proof of Theorem \ref{Theorem. special boundedness: general case}]
    Let $\pi:(X',\D')\to (X,\D)$ be a small $\bQ$-factorialization, and set $f'=f\circ\pi$. Then $f':(X',\D')\to Z\ni o$ is a weak log Fano fibration germ with $\BW(X',\D')=\BW(X,\D)$. By Proposition \ref{Proposition. round up to finite coefficient set}, after possibly shrinking $Z$ around $o$, there exist an $N\in \bZ_{>0}$ depending only on $n, \eta, \epsilon$ and a $\bQ$-divisor $\D'^+\ge \D'$, such that
    \begin{enumerate}
    \item $N\D'^+$ is integral, $(X',\D'^+)$ is klt,
    \item $-(K_{X'}+\D'^+)$ is big over $Z$. Moreover, if $\phi':(X',\D'^+)\dasharrow (Y,\D_Y^+)$ is the ample model of $-(K_{X'}+\D^+)$ over $Z$, then $g:(Y,\D^+_Y)\to Z\ni o$ is a log Fano fibration germ with $\BW(Y,\D_Y^+)\ge 2^{-n}\epsilon$.
\end{enumerate}
Let $\phi: X\dasharrow Y$ be the induced birational contraction. By the negativity lemma and $\D'^+\ge \D'$, we have $$\phi^*(K_Y+\D^+_Y)\ge K_X+\D.$$
Since $N\D^+_Y$ is integral, Theorem \ref{Theorem. special bdd finite coeff case} gives a special test configuration $(\cY,\cD^+_\cY)\to \cZ$ of $g:(Y,\D_Y^+)\to Z\ni o$, such that its central fibre $(\cY_0,\cD^+_{\cY_0})$ belongs to a bounded family of log Fano fibration germs. Following the proof of \cite[Lemma 4.24]{HQZ25}, we construct a special test configuration $(\cX,\cD)\to \cZ$ of $f:(X,\D)\to Z\ni o$ from $(\cY,\cD^+_\cY)\to \cZ$, whose central fibre belongs to a log bounded family. 

Let $E_1,...,E_r$ be the prime divisors on $X$ that are contracted by $\phi$. Each $E_i\times(\bA^1 \backslash\{0\})$ is identified with a divisor $\cE_i$ over $\cY$. The above inequality implies that $a(E_i,Y,\D_Y^+)\le 0$ for each $i$. Thus, $a(\cE_i,\cY,\cD^+_\cY)\le 0$. By \cite[Corollary 1.4.3]{BCHM10}, there exists a $\mathbb{G}_m$-equivariant projective birational morphism $\cW\to\cY$, with $\CW$ $\bQ$-factorial, extracting precisely $\cE_1,...,\cE_r$. Moreover, $\cW$ is of Fano type over $\cZ$, $\cW_0$ is irreducible (all exceptional divisors of $\cW\to\cY$ dominate $\IA^1$), and the induced birational map $\cW\backslash \cW_0\dasharrow \cX\times (\bA^1\backslash\{0\})$ is isomorphic in codimension one. Choose a sufficiently divisible $l_0\in \bZ_{>0}$ such that $L=-l_0(K_X+\D)$ is ample Cartier. Choose a Weil divisor $\cL$ on $\cW$ whose restriction to $\cW\backslash \cW_0$ is the birational pullback of $L\times (\bA^1\backslash\{0\})$. Then $\cL$ is $\bQ$-Cartier. Take the ample model $\Psi:\CW\dasharrow \CX$ of $\cL$ over $\cZ$ which is automatically $\mathbb{G}_m$-equivariant. By construction $\cX\backslash \cX_0\cong \cX\times (\bA^1\backslash\{0\})$ and the induced map $\Phi:\cX\dasharrow \cY$ extends $\phi$. Moreover, $\cW_0$ is not in the base locus of $\cL$. Thus $\Psi$ is an isomorphism at its generic point. It follows that $\cX_0$ is the strict transform of $\cW_0$, and we have an induced birational map $\phi_0:\cX_0\dasharrow \cY_0$. 

Let $\cD$ be the closure of $\D\times(\bA^1\backslash\{0\})$ in $\cX$, and let $\cL_{\cX}$ be the strict transform of $\cL$. We have $\cL_\cX\sim_\bQ -l_0(K_\cX+\cD)$. Thus $-(K_\cX+\cD)$ is $\bQ$-Cartier and ample over $\cZ$. The negativity lemma gives $\Phi^*(K_\cY+\cD^+_\cY)\ge K_\cX+\cD$. Moreover, $\Phi^*\cY_0=\cX_0$. Consequently, 
$$\Phi^*(K_\cY+\cY_0+\cD^+_\cY)\ge K_\cX+\cX_0+\cD.$$
Since $(\cY,\cY_0+\cD^+_\cY)$ is plt, so is $(\cX,\cX_0+\cD)$. Hence
$(\cX,\cD)\to \cZ$ is a special test configuration of $f:(X,\D)\to Z$.  Thus by \cite[Lemma 4.23]{HQZ25}, we have $$\phi^*_0(K_{\cY_0}+\cD^+_{\cY_0}):=K_{\cX_0}+\D_0\ge K_{\cX_0}+\cD_0.$$
By \cite[Theorem 4.13]{HQZ25}, the set of fibrations $(\cX_0,\D_0)\to \cZ_0$ is log bounded. Thus, the set of $(\cX_0,\Supp\cD_0)\to \cZ_0$ is also log bounded. This proves the theorem.
\end{proof}
\begin{remark}
    In the case $\dim Z=0$, the set of couples $(X,\Supp(\D))$ is log bounded. Indeed, since $\BW(X,\D)\ge \epsilon$, Theorem \ref{Theorem. local-to-global inequality} and \cite[Theorem 6.13]{LLX18} imply that $(X,\D)$ is $\epsilon'$-lc for some $\epsilon'>0$ depending only on $n, \epsilon$. The claim follows from \cite[Theorem 1.1]{Bir21} and $\Coeff(\D)\ge \eta$. If, in addition, $\Coeff(\D)\seq I$ for a fixed finite set $I\seq [0,1]\cap\bQ$, then the pairs $(X,\Delta)$ are bounded. (compare this to \cite[Theorem 6.3]{BLXZ23})
\end{remark}

\begin{remark}
    The conclusion of \cite[Theorem 4.3]{HQZ25} still holds if the assumption $\hvol_{X}(\D)\ge \epsilon$ is replaced by $\BW(X)\ge \epsilon$. 
    That is, for fixed $n\in \bZ_{>0}$ and $\epsilon,\eta>0$, the set $\cS$ of $n$-dimensional log Calabi-Yau fibration germs $(X,\D)\to Z\ni o$ such that $X$ is of Fano type over $Z$, $\Coeff(\D)\ge \eta$, and $\BW(X)\ge \epsilon$ is \emph{log specially bounded} in the sense of \cite[Definition 2.30]{HQZ25}. Here for a Fano type fibration germ $X\to Z\ni o$, we define $\BW(X)$ to be the weighted volume of the ample model of $-K_X$ over $Z$, as in the proof of Proposition \ref{Proposition. round up to finite coefficient set}.

    Indeed, following the proof of \cite[Theorem 4.3]{HQZ25}, we may assume $\eta\in \bQ$ and set $D=\frac{\eta}{2}\Supp(\D)$. Then $(X,D)$ is of Fano type over $Z$. Let $\phi:(X,D)\dasharrow (Y,D_Y)$ be the ample model of $-(K_X+D)$ over $Z$. Since $D\le \frac{1}{2}\D$, by a similar argument as in the proof of Proposition \ref{Proposition. round up to finite coefficient set}, we have 
    $$\BW(Y,\D_Y)\ge 2^{-n}\BW(X)\ge 2^{-n}\epsilon.$$
    Therefore, the set of log Fano fibration germs $(Y,\D_Y)\to Z\ni o$ is specially bounded by Theorem \ref{Theorem. special bdd finite coeff case}. The rest of the proof is identical to that of \cite[Theorem 4.3]{HQZ25}.
\end{remark}

\subsection{Weighted volumes in general type MMP}
For the definition of {\it log canonical volume}, we refer to \cite[Definition 3.9]{HQZ25}.
\begin{proof}[Proof of Theorem \ref{Theorem. hvol ge 1/r W and W ge lc volume}] The first inequality is settled in Theorem \ref{Theorem. hvol(C) ge l_0^-1 W(X)}. For the second inequality, we may assume that $H\sim_\bQ -(K_X+\D)$ after possibly shrinking $Z$ around $o$. Fix an admissible graded linear series $V_\bullet$ of $H$. For sufficiently divisible $m$, we may identify each $V_m$ as a subspace of $R_m:=H^0(X,-m(K_X+\D))$. By the definition of $\hvol_{X,\Delta}(H)$, it suffices to prove that $$\BW(X,\D)\ge \vol(V_\bullet).$$
Fix $v\in \Val^*_{X,o}$ and write $A=A_{X,\D}(v)$. Since $V_\bullet$ is admissible, for every section $0\neq s\in V_m$, we have $$0\le A_{X,\D+\frac{1}{m}\div(s)}(v)=A-\frac{v(s)}{m}.$$
Hence $v(s)\le mA$. Consider the filtration $\cF^\lambda_v R_m=\{s\in R_m\,\,|\,\, v(s)\ge \lambda\}$ on $R_m$ associated to $v$. For every $t>A$, it implies that $V_m\cap \cF^{mt}_v R_m=\{0\}$. Therefore we have an injection $V_m\hookrightarrow R_m/\cF^{mt}_v R_m.$ Thus, for any $t>A$, we have $\dim V_m\le \ell(R_m/\cF_v^{mt}R_m)$.
Dividing by $m^n/n!$, and taking the limit gives $$\vol(v;t)\ge \vol(V_\bullet) \quad \quad\text{for every} \,\,t>A.$$
Thus, 
\begin{eqnarray*}
\BW_{X,\D}(v)&=&e^A\int_0^\infty e^{-t}\vol(v;t)\dif t\\
&\ge& e^A \int_A^\infty e^{-t}\vol(v;t)\dif t  \\
 &\ge& e^A \vol(V_\bullet)\int_A^\infty e^{-t}\dif t=\vol(V_\bullet).
\end{eqnarray*}
Taking the infimum over $v$ and then the supremum over admissible $V_\bullet$, we obtain $$\BW(X,\D)=\mathop{\inf}_{v\in \Val^*_{X,o}}\BW_{X,\D}(v)\ge \mathop{\sup}_{V_\bullet\,\,\text{admissible}}\vol(V_\bullet)=\hvol_{X,\D}(H).$$
\end{proof}
As an immediate consequence of Theorem \ref{Theorem. hvol ge 1/r W and W ge lc volume}, the weighted volumes are bounded away from zero in general type MMP.

\begin{proof}[Proof of Corollary \ref{Corollary. bound weihgted volume in MMP}]
Note that $\BW(X',\D')\in \BW_{n,I}$ (defined in Corollary \ref{Corollary. Weighted volume discrete away from 0}), where $n:=\dim X$ and $I$ is the coefficient set of $\Delta$. By Corollary \ref{Corollary. Weighted volume discrete away from 0}, it suffices to prove that there exists $\epsilon>0$ such that $\BW(X',\D')\ge \epsilon$.
If $K_X+\D$ is big, we may choose a big $\bQ$-divisor $\D_0\ge \D$ such that $(X,\D_0)$ is klt, $K_X+\D_0\sim_{\bQ}\lambda(K_X+\D)$ for some $\lambda>0$. Therefore, every $(K_X+\D)$-MMP is also a $(K_X+\D_0)$-MMP. By the argument in the proof of Proposition \ref{Proposition. round up to finite coefficient set}, we have $\BW(X',\D')\ge \BW(X',\D'_0)$. Thus, to establish the lower bound, we may assume that $\D$ is big. 

We claim that there exists $\delta\in \bQ_{>0}$ such that for any sequence of steps of $(K_X+\D)$-MMP $(X,\D)\dasharrow (Y,\D_Y)$ and any $(K_Y+\D_Y)$-negative extremal ray $R$, we have $$(K_Y+(1+\delta)\D_Y)\cdot R<0.$$
Indeed, by \cite[Theorem 1.1]{HQZ25}, there exists $l_0\in \bZ_{>0}$ depending only on the original pair $(X,\D)$, such that the Cartier index of any Weil divisor on $Y$ is at most $l_0$. 
After replacing $l_0$ with a bounded multiple, we may assume that $l_0(K_Y+\D_Y)$ is Cartier. Choose $\delta\in \bQ_{>0}$ with $\delta<1/(2nl_0)$ such that $(X,(1+\delta)\D)$ is klt. If $\D_Y\cdot R\le 0$, the assertion is immediate. Otherwise, $K_Y\cdot R<0$. By the boundedness of length of extremal rays, we may choose a rational curve $C$ spanning $R$ such that $0<\D_Y\cdot C<-K_Y\cdot C\le 2n$. 
Since $l_0(K_Y+\D_Y)$ is Cartier, we have $(K_Y+\D_Y)\cdot C\le -l_0^{-1}$. Consequently, $$(K_Y+(1+\delta)\D_Y)\cdot C\le-l_0^{-1}+2n\delta<0.$$
This proves the claim. In particular, any sequence of steps of $(K_X+\D)$-MMP is also a sequence of steps of $(K_X+(1+\delta)\D)$-MMP. Thus, $(X',(1+\delta)\D')$ is klt and $-(K_{X'}+(1+\delta)\D')$ is ample over $Z$. Set $\epsilon=\hvol_{X,\D}(\delta \D)$. Since $\D$ is big and $(X,(1+\delta)\D)$ is klt, we have $\epsilon>0$. By \cite[Lemma 3.11]{HQZ25}, $\hvol_{X',\D'}(\delta\D')\ge \epsilon$. After possibly shrinking $Z$ around $o$, we may choose an effective ample $\bQ$-divisor $H\sim_{\bQ}-(K_{X'}+(1+\delta)\D')$. Thus, $H+\delta\D'\sim_{\bQ}-(K_{X'}+\D')$. By \cite[Lemma 3.15]{HQZ25}, we have $\hvol_{X',\D'}(\delta\D'+H)\ge \hvol_{X',\D'}(\delta \D')\ge \epsilon$. 
Finally, by the second inequality of Theorem \ref{Theorem. hvol ge 1/r W and W ge lc volume}, we have 
$$\BW(X',\D')\ge \hvol_{X',\D'}(\delta \D'+H)\ge \epsilon.$$

\end{proof}

\begin{remark}\label{rmk. BW along MMP type contractions}
    We can also prove the following result in the spirit of \cite[Theorem 3.2(3)]{HQZ25}. Let $(X,\D+D)$ be a klt pair where $\D,D\ge 0$ and $D$ is big. 
    Then there exists $\epsilon>0$ depending only on $X,\D$ and $D$ such that for any MMP type contraction (see \cite[Definition 2.12]{HQZ25}) $\phi:(X,\D+D)\dasharrow (Y,\D_Y+D_Y)$ with $\D_Y\ge 0$ and $D_Y=\phi_*D$, and any log Fano fibration germ $(Y,\D_Y+D_Y)\to Z\ni o$, we have $\BW(Y,\D_Y)\ge \epsilon$. 
    %Here we define $\BW(Y,\D_Y)$ by passing to the ample model of $-(K_Y+\D_Y)$ over $Z$, as in the proof of Proposition \ref{Proposition. round up to finite coefficient set}.

    Indeed, let $\psi: (Y,\D_Y)\dasharrow (Y',\D_{Y'})$ be the ample model of $-(K_Y+\D_Y)$ over $Z$. Choose an ample $\bQ$-divisor $0\le H\sim_\bQ -(K_Y+\D_Y+D_Y)$ such that $(Y,\D_Y+D_Y+H)$ is klt. Set $D_{Y'}=\psi_*D_Y$ and $H'=\psi_* H$. By Theorem \ref{Theorem. hvol ge 1/r W and W ge lc volume} and \cite[Lemma 3.11 and 3.15]{HQZ25}, we have 
    \begin{eqnarray*}
    \BW(Y,\D_Y)%=\BW(Y',\D_{Y'})
    \ge \hvol_{Y',\D_{Y'}}(D_{Y'}+H')%\\
    \ge\hvol_{Y,\D_{Y}}(D_Y+H)\ge\hvol_{Y,\D_Y}(D_Y)\ge \hvol_{X,\D}(D).
    \end{eqnarray*}
    We may take $\epsilon=\hvol_{X,\D}(D)>0$.
\end{remark}

\section{Boundedness of polarized log Fano fibration germs}
\label{Section. Boundedness of polarized log Fano fibration germs}
In this section, we prove Theorem \ref{Theorem. Boundedness of K-ss FFG}. In fact, we prove a more general result (Theorem \ref{Theorem. Boundedness of FFG with ratio bdd from below}). This result can be viewed as a relative version of \cite[Theorem 1.4]{XZ24}.
%In order to establish the moduli theory of K-semistable Fano fibration germs, we need to build the boundedness. We follow the idea of \cite{HQZ25} by considering the boundedness of the associated relative cone $C$. 

\textbf{Set-up.}
Let $f:(X,\D)\to Z\ni o$ be a log Fano fibration germ of dimension $n$. Fix $l_0\in \bZ_{>0}$ such that $l_0(K_X+\D)$ is a Weil divisor. Let $p\in(C,\D_C)$ be the relative cone over $f:(X,\D)\to Z\ni o$ with respect to $-l_0(K_X+\D)$, which carries a natural $\IG_m$-action. Let $\rho$
be the co-weight vector reading the $j$-grading of $R=\oplus_{j\in\IN} R_j$, where $R_j=H^0(X,-jl_0(K_X+\D))$.

The following estimate is a key ingredient in the proof of Theorem \ref{Theorem. Boundedness of FFG with ratio bdd from below}.

\begin{lem}
\label{Lemma. hvol(w)  le  l_0^-1(1+e) A^n W(v)} Let $v\in \Val^*_{X,o}$ be a quasi-monomial valuation, and set
$w=v_{l_0\rho}$. Then 
$$\hvol_{C,\D_C}(w) \le l_0^{-1}(e+1)\cdot (A_{X,\D}(v)+1)^n\BW_{X,\D}(v). $$ 
\end{lem}
\begin{proof}
By Lemma \ref{Lemma. vol of the induced cone valuation}, we have $\vol_C(w) = l_0^{-1} \int_0^{+\infty} \frac{\DH_v(\dif x)}{(x+1)^{n+1}}$.  We may split the integration into two part $\int_0^1$ and $\int_1^\infty$. Note that for any $n\ge 1$ and $x\in [0,1]$, we have $e^x\le (x+1)^{n+1}$. Then 
\begin{eqnarray*}
\label{Eqnarray. int 0 1 estimate}
\int_0^1 \frac{\DH_v(\dif x)}{(x+1)^{n+1}} \le \int_0^1 e^{-x}\DH_v(\dif x) \le \int_0^\infty  e^{-x}\DH_v(\dif x). 
\end{eqnarray*}
Set $V(x)=\vol(v;x)$. By \cite[Theorem 4.7]{HMQWZ}, the function $x^{-n}V(x)$ is non-increasing on $(0,+\infty)$. Hence, for $x\ge 1$, we have $$V(x) \le x^n V(1), \quad \DH_v(\dif x) =\dif V(x)\le \frac{nV(x)}{x}\dif x\le nV(1)\cdot x^{n-1}\dif x.$$  
Hence 
\begin{eqnarray*}
\label{Eqnarray. int 1 infty estimate 1}
\int_1^\infty \frac{\DH_v(\dif x)}{(x+1)^{n+1}} 
\le V(1) \int_1^\infty \frac{nx^{n-1}\dif x}{(x+1)^{n+1}} 
= (1-2^{-n})V(1) < V(1). 
\end{eqnarray*}
On the other hand, since $\int_0^1 e^{-x} \DH_v(\dif x) \ge e^{-1} V(1)$, we have
\begin{eqnarray*}
\label{Eqnarray. int 1 infty estimate 2}
V(1) \le e\cdot \int_0^1 e^{-x} \DH_v(\dif x) 
\le e\cdot \int_0^\infty e^{-x} \DH_v(\dif x) . 
\end{eqnarray*}
Since $A_{C,\D_C}(w)=A_{X,\D}(v)+1$, we conclude by 
\begin{eqnarray*}
\hvol_{C,\D_C}(w) 
&=& l_0^{-1}(A_{X,\D}(v)+1)^{n+1} \int_0^{+\infty} \frac{\DH_v(\dif x)}{(x+1)^{n+1}} \\
&\le & l_0^{-1}(A_{X,\D}(v)+1)^{n+1} (e+1) e^{-A_{X,\D}(v)} \int_0^{+\infty} e^{A_{X,\D}(v)-x}\DH_v(\dif x) \\
&\le & l_0^{-1} (e+1)\cdot (A_{X,\D}(v)+1)^n \BW_{X,\D}(v).
\end{eqnarray*}
Here the last inequality follows from $(A_{X,\D}(v)+1)e^{-A_{X,\D}(v)}\le 1$.
\end{proof}

\begin{remark}
    Let $v_0$ be the quasi-monomial minimizer of the weighted volume. By the estimate in the proof of Lemma \ref{Lemma. hvol(w)  le  l_0^-1(1+e) A^n W(v)}, we have
    \begin{eqnarray*}
    l_0\hvol(p,C,\D_C)&\le& l_0\hvol_{C,\D_C}((v_0)_{l_0\rho})\\&\le& (e+1)(A_{X,\D}(v_0)+1)^{n+1}e^{-A_{X,\D}(v_0)}\BW(X,\D).
    \end{eqnarray*}
    Combining this with Theorem \ref{Theorem. hvol(C) ge l_0^-1 W(X)} and noting that $(x+1)^{n+1}e^{-x}$ is maximized at $x=n$, we obtain that
    $$\BW(X,\D)\le l_0\hvol(p,C,\D_C)\le (e+1)(n+1)^{n+1}e^{-n}\BW(X,\D).$$
\end{remark}

We say that a valuation $v \in \Val_{X,o}^*$ is {\it normalized} if the function $\IR_{>0}\ni x\to \BH(xv)$ is minimized by $x=1$. In this case, we have $A_{X,\D}(v) \le n$ by \cite[Proposition 5.8]{HMQWZ}. A Reeb vector $\xi$ on $X$ is called {\it normalized} if the associated valuation $\wt_\xi \in \Val_{X,o}^*$ is normalized. 

We are ready to prove the main theorem.
\begin{thm}
\label{Theorem. Boundedness of FFG with ratio bdd from below}
For any $n \in \IZ_{>0}$, $\vep, \theta >0$ and finite subset $I\seq \IQ\cap [0,1]$, the set $\CS$ of $n$-dimensional polarized log Fano fibration germs $f:(X, \D; \xi)\to Z\ni o$ with good $\IT$-action such that  $$\Coeff(\D)\seq I, \quad\BW(X,\D)\ge \vep,\quad\BW(X,\D) \ge \theta\BW_{X,\D}(\wt_\xi)$$ is bounded. (Definition \ref{Definition. Boundedness of polarized FFG})
\end{thm}

\begin{proof} Choose $a>0$ such that $a\xi$ is normalized. Thus, $\BW_{X,\D}(\wt_\xi)\ge \BW_{X,\D}(\wt_{a\xi})$. After replacing $\xi$ with $a\xi$,   
we may assume that $\xi$ is normalized.
Choose an $l_0\in \bZ_{>0}$ such that $l_0I\seq \IZ$. Let $f: (X,\D;\xi) \to Z\ni o$ with good $\IT$-action be an element in $\CS$. Let $p\in (C,\D_C)$ be the relative cone over it with respect to $-l_0(K_X+\D)$ and let $\rho$
be the co-weight vector reading the $j$-grading of $R=\oplus_{j\in\IN} H^0(X,-jl_0(K_X+\D))$. Then $p\in (C,\D_C)$ is a log Fano cone singularity with good $\IT\times \IG_m$-action (\cite[Definition 2.12 and 2.23]{LX18}). Set $$\hat{\xi}=\xi+l_0\bigl(A_{X,\D}(\wt_\xi)+1\bigr)\rho.$$ Then $\wt_{\hat{\xi}}(s) = \wt_{\xi}(s) + jl_0$ for any $0\neq s\in H^0(X,-jl_0(K_X+\D))$. In particular, $\hat{\xi}\in \Reeb(C,\IT\times \IG_m)$ and $\wt_{\hat{\xi}}=(\wt_{\xi})_{l_0\rho}$.

By Theorem \ref{Theorem. hvol(C) ge l_0^-1 W(X)} and Lemma \ref{Lemma. hvol(w)  le  l_0^-1(1+e) A^n W(v)}, we have 
$$\hvol(p, C,\D_C) \ge l_0^{-1} \BW(X,\D) \ge l_0^{-1} \epsilon, $$
and 
$$\hvol_{C,\D_C}(\wt_{\hat{\xi}}) \le l_0^{-1} (e+1) (n+1)^n \BW_{X,\D}(\wt_\xi).  $$ Here we use the $A_{X,\D}(\wt_\xi)\le n$, since $\xi$ is normalized. Consequently,
$$
\Theta(C,\D_C; \hat{\xi}) = \frac{\hvol(p,C,\D_C)}{\hvol_{C,\D_C}(\wt_{\hat{\xi}})} 
\ge c_n \frac{\BW(X,\D)}{\BW_{X,\D}(\wt_\xi)} 
\ge c_n \theta, 
$$ 
where $c_n=(e+1)^{-1}(n+1)^{-n}.$ Let $\la\xi\ra$ be the torus generated by $\xi$. By slightly perturbing the coefficient of $\rho$ in $\hat{\xi}$ and using \cite[Lemma 2.11]{Zhuang23b}, we may choose a Reeb vector $\eta\in \Reeb(C,\IT\times \IG_m)$ such that 
$$\la\eta\ra=\la\xi\ra\times \mathbb{G}_m, \quad \Theta(C,\D_C; \eta)\ge \frac{c_n\theta}{2}.$$ 
Note that $\Coeff(\D_C)\seq I\cup \{1-l_0^{-1}\}$. By \cite[Theorem 1.4]{XZ24}, the set of polarized log Fano cones $p\in(C,\D_C;\eta)$ is bounded (\cite[Definition 2.16]{XZ24}). It follows that there exists a $\IQ$-Gorenstein family $\CB \seq
(\CC, \cD_\CC) \to \CB$ of klt singularities over a finite type base $\cB$, with the action of an algebraic torus $\IT$ over $\CB$. Every $p\in (C, \D_C; \eta)$ is isomorphic to some $b \in(\CC_b, \cD_{\CC,b};\eta_b)$, where $\eta_b\in \Reeb(\IT_b)$. Since $\la\eta\ra=\la\xi\ra\times \mathbb{G}_m$, this isomorphism identifies $\la\xi\ra\times \mathbb{G}_m$ with a subtorus of $\IT_b$. In particular, we have a one-parameter subgroup of $\IT_b$, generated by the image $\rho_b$ of $\rho$.

By base change, we may assume that on each connected component $\CB_1,...,\CB_k$ of $\CB$, we have $\IT=\IT_i\times\CB$. Suppose $b\in \CB_i$, and identify $\IT_i$ with $\IT_b$. As in the proof of Theorem \ref{Theorem. special bdd finite coeff case}, \cite[Lemma 2.17 and Lemma 2.18]{HQZ25} imply that only finitely many $\rho_b\in N(\IT_i)$ can occur. Consequently, we get a $\bQ$-Gorenstein family $(\cX,\cD)\to\cZ$ of log Fano fibration germs over a finite type $\cB$ by taking quotients of those $\IG_m$-actions.
By construction, the quotient torus $\IT_b/\IG_m$ induces a good action on $(\cX_b,\cD_b)\to \cZ_b\ni o_b$. The latter is identified with $(\cC_b\backslash \cC_b^{\IG_m},\cD_b\backslash\cD_b^{\IG_m})/\IG_m\to \cC_b/\!\!/\IG_m\ni o_b$ (where $o_b$ is the image of $b\in \cC_b$ in the GIT quotient). Denote $\xi_b=q_b(\eta_b)\in N(\IT_b/\IG_m)_\bR$ under the natural projection $q_b:N(\IT_b)_{\bR}\to N(\IT_b/\IG_m)_\bR$.
It is easy to see that we have an isomorphism of polarized log Fano fibration germ $$f:(X,\D;\xi)\to Z\ni o\cong f_b:(\cX_b,\cD_b;\xi_b)\to \cZ_b\ni o_b.$$ Thus $\cS$ is bounded.
\end{proof}

\begin{proof}[Proof of Theorem \ref{Theorem. Boundedness of K-ss FFG}]
    %By \cite[Theorem 6.13]{HMQWZ}, a polarized log Fano fibration germ $(X,\D;\xi)\to Z\ni o$ is K-semistable if and only if the $\BH$-invariant $\BH(X,\D)$ (and hence the Weighted volume $\BW(X,\D)$) is minimized by $\wt_\xi$.
 By definition $\wt_\xi$ is the minimizer of the weighted volume $\BW(X,\D)$. Therefore, we conclude by taking $\theta=1$ in Theorem \ref{Theorem. Boundedness of FFG with ratio bdd from below}.
\end{proof}

\begin{remark}
    In Theorem \ref{Theorem. Boundedness of K-ss FFG}, we may further assume that the Reeb vector $\xi_{i,b}$ in Definition \ref{Definition. Boundedness of polarized FFG} is independent of $b\in B_i$, for each $i$. 
    Indeed, arguing as in the proof of \cite[Theorem 4.3]{XZ24}, after possibly further stratifying $B_i$, we may assume that both the Reeb cone $\Reeb=\Reeb(\cX_{i,b},\IT_i)$ and weighted volume function 
    $$\BW|_\reeb:\xi \longmapsto \BW_{\cX_{i,b},\cD_{i,b}}(\wt_\xi)$$
    on the Reeb cone are independent of $b\in B_i$. Moreover, this function is strictly convex on $\Reeb$ by \cite[Example 6.10]{HMQWZ}.
 Hence its unique minimizing vector $\xi_{i,b}$ is independent of $b\in B_i$ by K-semistability (Definition \ref{Definition. k-ss pol FFG}).
\end{remark}

\begin{proof}[Proof of Corollary \ref{Corollary. Weighted volume discrete away from 0}]
Let $f:(X,\D)\to Z\ni o$ be a log Fano fibration germ with $\dim X=n$ and $\Coeff(\D)\seq I$.
  By \cite[Theorem 1.1 and Corollary 6.21]{HMQWZ}, it has a special degeneration to a K-semistable polarized log Fano fibration germ $f_0:(X_0,\D_0;\xi_0)\to Z_0\ni o_0$ with $\BH(X,\D)=\BH(X_0,\D_0)$. Hence, $\BW(X,\D)=\BW(X_0,\D_0)$. Moreover, $\Coeff(\D_0)$ is contained in the finite set $$I^+:=\{\sum_i m_ia_i\,\,|\,\, m_i\in \bN, a_i\in I\}\cap[0,1].$$ 
Therefore, Corollary \ref{Corollary. Weighted volume discrete away from 0} follows from Theorem \ref{Theorem. Boundedness of K-ss FFG}, and the constructibility of $\BH$-invariant (and hence weighted volume function) in bounded families \cite[Corollary 5.18]{HMQWZ}.
\end{proof}

\bibliographystyle{alpha}
\bibliography{ref}

\end{document}